\documentclass[11pt,a4paper]{article}
\usepackage[T1]{fontenc}
\usepackage[english]{babel}
\usepackage[a4paper,top=22mm,bottom=23mm,left=25mm,right=25mm]{geometry}
\usepackage{lmodern,microtype,amsmath,amssymb,amsthm,mathtools}
\usepackage{enumitem}
\usepackage{needspace}

\usepackage[pdfencoding=auto,hidelinks,bookmarksopen=true]{hyperref}

\hypersetup{pdftitle={Besov regularity of sub-Riemannian geodesics},
 pdfauthor={Enrico Le Donne and Lev Lokutsievskiy}}
\newtheorem{theorem}{Theorem}[section]
\newtheorem{proposition}[theorem]{Proposition}
\newtheorem{lemma}[theorem]{Lemma}
\newtheorem{corollary}[theorem]{Corollary}

\theoremstyle{definition}
\newtheorem{definition}[theorem]{Definition}

\theoremstyle{remark}
\newtheorem{remark}[theorem]{Remark}
\numberwithin{equation}{section}
\newcommand{\R}{\mathbb R}
\newcommand{\N}{\mathbb N}
\providecommand{\coloneq}{\coloneqq}
\DeclareMathOperator{\Span}{span}
\DeclareMathOperator{\ev}{ev}
\DeclareMathOperator{\Diff}{Diff}
\DeclareMathAlphabet{\mathdutch}{U}{dutchcal}{m}{n}
\newcommand{\modulus}{\mathdutch{m}}

\makeatletter
\renewcommand{\@maketitle}{%
  \begingroup\centering
  {\LARGE\@title\par}\medskip
  {\large\begin{tabular}[t]{c}\@author\end{tabular}\par}\smallskip
  {\@date\par}\endgroup}
\makeatother
\newcommand{\address}[2][]{%
  \par\medskip\noindent\textsc{#1}\par\nobreak
  \noindent#2\par}
\newcommand{\email}[1]{%
  \nobreak\noindent\emph{E-mail address:} \href{mailto:#1}{\nolinkurl{#1}}\par}
\title{Besov regularity of sub-Riemannian geodesics}
\author{Enrico Le Donne \and Lev Lokutsievskiy}
\date{\small 23 December 2026}

\begin{document}
\maketitle
\begin{abstract}
Until 2025, sub-Riemannian geodesics were expected to be smooth.
Recent examples show that geodesics may fail to be differentiable.
Still, we prove some general regularity results:
To each sub-Riemannian geodesic we associate an integer, which we call its {\em degree of abnormality}, and we prove that each geodesic has Besov regularity with an exponent associated with the degree of abnormality.
In particular, geodesics have H\"older derivatives when the abnormality degree is at most $4$.
This threshold is sharp.

We draw two further conclusions.
\begin{enumerate}[label=\textup{(\alph*)},leftmargin=*,nosep]
\item Every geodesic on a sub-Riemannian manifold of step at most five is of class $C^{1,1/8}$.
\item The set of non-differentiability points has Hausdorff dimension bounded away from $1$, quantitatively in terms of the abnormality degree.
\end{enumerate}
\end{abstract}

{\small\linespread{0.92}\selectfont\tableofcontents}

\linespread{0.93}\selectfont
\section{Introduction}\label{sec: main}

\subsection{The bracket flag and the control}\label{sub: bracket flag}

A \emph{sub-Riemannian manifold} $(M,\,\Delta,\,g)$ consists of a smooth manifold $M$, a smooth bracket-generating subbundle $\Delta$ of $TM$ and a smooth inner product $g$ on $\Delta$. By definition, the rank of $\Delta$ is constant.
An absolutely continuous curve $\gamma$ is \emph{horizontal} if $\dot\gamma(t)\in\Delta_{\gamma(t)}$ almost everywhere.
We measure speed and length of horizontal curves using the inner product on $\Delta$.
By definition, a \emph{geodesic} is a horizontal curve of constant speed that minimizes length among horizontal curves with the same endpoints.

The regularity of geodesics is a basic problem in sub-Riemannian geometry; see~\cite{Agrachev2014,Monti2014survey,LeDonneBook2025}.
Geodesics satisfying the normal equation are smooth, whereas strictly abnormal minimizers can lose regularity; see~\cite{ABB2020} for the general framework.
The first non-$C^3$ examples have been presented in~\cite{CJMRSSS2025,Socionovo2025} and~\cite{RossiSchiavoniPiazzaSocionovo2026}.
In~\cite{CavallucciLeDonneNicolussiGolo2026,CLN}, for every $\alpha\in(0,1)$, the authors constructed geodesics that are not $C^{1,\alpha}$.
Subsequently, in~\cite{WangZelenko2026}, we finally had the first example with discontinuous velocity.

Few general regularity results are known.
Length minimality rules out corners~\cite{HakavuoriLeDonne2016}.
At every interior time, the set of tangents of a geodesic contains a horizontal line~\cite{MontiPigatiVittone2018}.
In Carnot groups of step at least two, all tangents of a geodesic project to minimizers in a proper quotient~\cite{HakavuoriLeDonne2023}.
For analytic structures, geodesics are analytic on an open dense set of their domains; see~\cite{Sussmann2014}.
Other positive regularity results are available in low rank and step~\cite{BCJPS2020} and for analytic structures in dimension three~\cite{BFPR2022}.

We prove Besov regularity estimates for geodesics in arbitrary sub-Riemannian manifolds.
To each geodesic we associate an integer, which we call its \emph{degree of abnormality}.
This integer determines the Besov exponent we obtain for the derivative of the geodesic.

First, we recall the definition of an abnormal curve.
Put $\Delta^\perp\coloneq \{(q,p)\in T^*M:p|_{\Delta_q}=0\}$.
We say that a horizontal curve $\gamma$ is {\em abnormal} if it admits an \emph{abnormal lift}, that is, an
absolutely continuous curve $(\gamma,p)$ in $\Delta^\perp$, with $p$ nowhere zero, whose
velocity lies almost everywhere in the kernel of the canonical symplectic form restricted
to $T\Delta^\perp$; see~\cite{Hsu1992} or Proposition~\ref{prop: PMP and Hsu}, which gives the equivalent
adjoint equation used below.

Second, to introduce the degree of abnormality, we recall the bracket flag associated to the subbundle $\Delta$:
Let $\mathcal D^1(\Delta)$ be the module of smooth vector fields tangent to $\Delta$.
Inductively, for $j\in \N$, let
$\mathcal D^{j+1}(\Delta)$ be the module generated by $\mathcal D^j(\Delta)$ and brackets $[X,Y]$ with
$X\in\mathcal D^1(\Delta)$ and $Y\in\mathcal D^j(\Delta)$. Set
\begin{equation}
\label{def: bracket flag}
\Delta^j_q\coloneq \{Y(q):Y\in\mathcal D^j(\Delta)\}
\end{equation}
and $\Delta^0_q\coloneq 0$.
Thus $\Delta^j_q$ is spanned by frame brackets of length at most $j$.

\begin{definition}[Degree of abnormality]\label{def: degree of abnormality}
Let $\gamma$ be a horizontal curve in a sub-Riemannian manifold $(M,\,\Delta,\,g)$.
The \emph{degree of abnormality} of $\gamma$, denoted by ${\rm deg_{ab}}(\gamma)$, is the largest $D\in\N$ for which some abnormal lift $(\gamma,p)$ satisfies $p(t)|_{\Delta^D_{\gamma(t)}}=0$ for every $t$.
Set ${\rm deg_{ab}}(\gamma)\coloneq 0$ when $\gamma$ has no abnormal lift.
\end{definition}

If $s$ is the least integer such that $\Delta^s_{\gamma(t)}=T_{\gamma(t)}M$ for every $t$, then $D\le s-1$.
Such an $s$ exists on a compact arc by bracket generation and the openness of linear independence.
\par\Needspace{6\baselineskip}
If $\Delta$ is equiregular, meaning that each $\Delta^j$ has locally constant rank, then
\[
 {\rm deg_{ab}}(\gamma)=\max\{j\in\N:\gamma\text{ is abnormal for }\Delta^j\},
\]
where $\max\varnothing\coloneq0$.
See Proposition~\ref{prop: equiregular degree}.

To quantify the regularity of geodesics, we use Besov spaces, a standard tool in functional analysis and analysis on metric spaces~\cite{Triebel1983,HashashPoliakovsky2026}.
\begin{definition}[Besov spaces of functions and curves]\label{def: besov}
Fix an interval $I\coloneq [a,b]$ and $\theta\in(0,1)$.
A vector-valued $v\in L^2(I)$ belongs to the {\em Besov space} $B^\theta_{2,\infty}(I)$ if
\begin{equation}\label{eq: besov first differences}
  \sup_{h\in(0,b-a)} h^{-\theta}
      \|v(\cdot+h)-v\|_{L^2(a,b-h)}<\infty .
\end{equation}
An absolutely continuous Euclidean curve is in $B^{1+\theta}_{2,\infty}$ when its
derivative is in $B^\theta_{2,\infty}$. For a manifold-valued curve we apply this
definition after a smooth embedding. Lemma~\ref{lm: besov globalization} explains its
independence of the embedding for the Lipschitz curves considered here.
\end{definition}

\subsection{The regularity theorem}\label{sub: regularity theorem}

For each $D\in\{2,3,\ldots\}$, define the exponent $\theta_D$ by
\begin{equation}\label{eq: exponents}
 \theta_D\coloneq
 \begin{cases}
 3/4,&D=2,\\
 2/3,&D=3,\\
 5/8,&D=4,\\
 2/(D-1),&D\in\{5,6,\ldots\}.
 \end{cases}
\end{equation}

\begin{theorem}[Besov regularity]\label{thm: main}
Let $\gamma$ be a geodesic on a compact interval in a sub-Riemannian manifold, and let $D \coloneq  {\rm deg_{ab}}(\gamma)$ be its degree of abnormality.
\begin{itemize}[topsep=3pt,itemsep=1pt]
\item If $D\in\{0,1\}$, then $\gamma$ is smooth.
\item If $D\in\{2,3,\ldots\}$, then
$\gamma\in B^{1+\theta_D}_{2,\infty}$, where $\theta_D$ is given by~\eqref{eq: exponents}.
\end{itemize}
In particular, the curve $\gamma$ is $C^{1,1/4}$ for $D=2$, $C^{1,1/6}$ for $D=3$, and $C^{1,1/8}$ for $D=4$.
\end{theorem}

The proof of Theorem~\ref{thm: main} is in Section~\ref{sub: main theorem proof}, on page~\pageref{sub: main theorem proof}.
It relies on the modulus estimate~\eqref{eq: comparison local modulus} in Lemma~\ref{lm: second difference comparison} and the two bounds on the exponent in~\eqref{eq: exponent restrictions}.
Lemma~\ref{lm: first difference bound} converts that estimate to a first-difference bound, and Lemma~\ref{lm: besov globalization} gives the Besov conclusions.
The comparison uses the replacement in Lemma~\ref{lm: r4 compression} and the cell displacement estimate in Lemma~\ref{lm: comparison cell}.
Lemma~\ref{lm: key geometry estimate} bounds the energy saving in terms of the length needed to correct the endpoint.
The projected cell displacement determines the exponent for $D\in\{2,3,4\}$, and the quadratic error in composition and exact correction determines it for $D>5$.
For $D=5$ the two bounds agree.

We draw two geometric consequences of Theorem~\ref{thm: main}.
The first concerns manifolds of low step.
Recall that a sub-Riemannian manifold $(M,\,\Delta,\,g)$, which we may simply denote by $M$,  has \emph{step at most $s$} if $\Delta^s_q=T_qM$ for every $q\in M$; and its {\em rank} is the dimension of the fiber of $\Delta$.
In Section~\ref{sub: maximum rank in dimension two} we bound the degree of abnormality in terms of the step.

\Needspace{7\baselineskip}
\begin{corollary}[H\"older regularity in low step]\label{cor: step intro}
Suppose that a sub-Riemannian manifold $M$ satisfies at least one of the following conditions.
\begin{enumerate}[label=\textup{(\alph*)},ref=\textup{(\alph*)},itemsep=1pt,topsep=3pt]
\item\label{it: step five} $M$ has step at most five.
\item\label{it: step six rank two} $M$ has step at most six and rank two.
\item\label{it: step six Carnot} $M$ is a sub-Riemannian Carnot group of step at most six.
\end{enumerate}
Then every geodesic in $M$ is of class $C^{1,1/8}$.
\end{corollary}

The proof is given in Section~\ref{sub: consequences of step bounds}.

The second consequence is a dimension bound on the set of times at which the geodesic fails to be differentiable.
For geodesics, this set is precisely the complement of the set of Lebesgue points of the velocity; see~\cite[Theorem~3.5(iii)]{MontiPigatiVittoneTangentCones2018}.
The bound is valid for manifolds of any step and is quantitative in terms of the degree of abnormality.

\begin{corollary}[Small non-differentiability set]\label{cor: exceptional}
Let $\gamma:I_0\to M$ be a geodesic in a sub-Riemannian manifold and let $D\coloneq  {\rm deg_{ab}}(\gamma)$ be its degree of abnormality.
Let $E_\gamma$ be the set of points where $\gamma$ is not differentiable.
\begin{itemize}
\item If $D\in\{0,\ldots,4\}$, then $E_\gamma$ is empty.
\item If $D\in\{5,6,\ldots\}$, then
\[
 \dim_{\mathrm H}E_\gamma\le 1-\frac{4}{D-1}.
\]
\end{itemize}
In particular, if $D=5$, then $\dim_{\mathrm H}E_\gamma = 0$.
\end{corollary}

Corollary~\ref{cor: exceptional} is a classical consequence of Besov-space theory:
Theorem~\ref{thm: main}, together with \cite[Theorem~1.7]{HashashPoliakovsky2026},  gives $\dot\gamma\in B^{\theta_D}_{2,\infty}$ and $\dim_{\mathrm H} E_\gamma\le 1-2\theta_D$.
For Carnot groups, Section~\ref{sec: carnot tangents} bounds $\dim_{\mathrm H}E_\gamma$ in terms of the step.

\Needspace{10\baselineskip}

\subsection{Future developments}\label{sub: future developments}

We announce the following two results, obtained with the help of AI.
We shall post the LLM-generated proofs on Hexagonmath.
These proofs refer to a companion paper we are preparing.
In that paper, we also prove the $C^1$ regularity of every geodesic with degree of abnormality equal to $5$.
In particular, combining this result with the argument in Section~\ref{sec: carnot tangents}, we obtain that every geodesic in a Carnot group of step at most seven is of class $C^1$.

\begin{theorem}\label{thm: degree five example}
There are sub-Riemannian structures of rank $5$ on $\R^8$ and geodesics of degree of abnormality $5$ that are not $C^{1,\alpha}$ for any $\alpha\in(0,1)$.
\end{theorem}

\begin{theorem}\label{thm: degree six example}
There are sub-Riemannian structures with geodesics of degree of abnormality $6$ that are not differentiable at an interior point.
\end{theorem}

\textit{The available example for Theorem~\ref{thm: degree six example} has step $7$ and very large rank.
However, failure of $C^1$ regularity at degree of abnormality $6$ already occurs for sub-Riemannian structures of rank $5$ on $\R^8$.}

We conclude by discussing the sharpness of our results.
The previously constructed geodesic by Wang and Zelenko~\cite{WangZelenko2026} has discontinuous velocity but has degree of abnormality 10.
Theorem~\ref{thm: degree six example} gives a stronger example.
Theorem~\ref{thm: main} strengthens the result of Lokutsievskiy and Zelikin~\cite{LokutsievskiyZelikin2023} on the $L^p$-H\"older continuity of the derivatives of geodesics.
Theorems~\ref{thm: main} and~\ref{thm: degree five example} show that the threshold $D\le4$ for H\"older continuity of the derivative is sharp.

\subsection{Funding}\label{sub:funding}
Enrico Le Donne has been partially supported by the Swiss National Science Foundation (grant 200021-204501 `{\it Regularity of sub-Riemannian geodesics and applications}').

\par\linespread{1}\selectfont

\section{Preliminaries and endpoint correction}\label{sec: needles}

This section collects the tools used in the proof of Theorem~\ref{thm: main}: the localization of Besov regularity (Lemma~\ref{lm: besov globalization}), an orthonormal frame of $\Delta$ along an injective curve (Lemma~\ref{lm: global frame}), the adjoint equation for abnormal lifts, and the transported layers $W_j$, which detect the degree of abnormality at the endpoint (Lemma~\ref{lm: duality}).
We then insert flows of bracket fields at fixed times and show that they compensate the endpoint displacement caused by any small perturbation of the control on an interval (Lemma~\ref{lm: end point map compensate}).
Finally, Lemma~\ref{lm: key geometry estimate} uses the minimality of the geodesic to bound the energy saved by such a perturbation in terms of the length of the inserted flows.

We write $\N\coloneq\{1,2,\ldots\}$.
We will denote by $M$ a sub-Riemannian manifold with horizontal subbundle $\Delta$ of rank $k$.
We consider curves $\gamma$ into $M$ defined on compact intervals.

\subsection{Reference frame and control}\label{sub: reference frame}

\begin{lemma}[Orthonormal frame along an injective curve]\label{lm: global frame}
Let $M$ be a sub-Riemannian manifold and let $\gamma\colon[0,1]\to M$ be a continuous injective curve.
Then there exist smooth vector fields $X_1,\ldots,X_k$ on $M$ that form an orthonormal frame of $\Delta$ on a neighborhood of $\gamma([0,1])$ and vanish outside a compact set.
\end{lemma}

\begin{proof}
Subdivide $\gamma$ into finitely many closed arcs, each admitting a smooth frame of $\Delta$ on a neighborhood.
By successive constant changes of basis, arrange that consecutive frames agree at their common endpoint.
By injectivity and compactness, we may shrink the neighborhoods so that only consecutive ones overlap and, by continuity, every convex combination of their frames remains a frame on the overlap.
A smooth partition of unity thus yields a frame near $\gamma([0,1])$.
Applying Gram--Schmidt and multiplying by a compactly supported cutoff equal to $1$ near the curve gives the desired vector fields.
\end{proof}

\begin{definition}[Reference frame and reference control]\label{def: reference fields}
Let $\gamma\colon[0,1]\to M$ be an injective Lipschitz horizontal curve on a sub-Riemannian manifold.
A \emph{reference frame} for $\gamma$ is a family of smooth, compactly supported vector fields $X_1,\ldots,X_k$ on $M$ forming an orthonormal frame of $\Delta$ on a neighborhood of $\gamma([0,1])$.
Every geodesic is injective by minimality and hence admits a reference frame by Lemma~\ref{lm: global frame}.

Fix a reference frame $X_1,\ldots,X_k$ for $\gamma$.
We call the control $u\in L^\infty([0,1];\R^k)$ of $\gamma$ in this frame \emph{the reference control}.
By orthonormality, $|u(t)|$ equals the speed of $\gamma$ almost everywhere.
When no frame is specified, \emph{a reference control} for $\gamma$ means its control in some reference frame.
Writing $X_w\coloneq\sum_{a=1}^k w_a X_a$ for $w\in\R^k$, we have
\begin{equation}\label{eq:Delta is span}
 \Delta=\Span(X_1,\ldots,X_{k})\quad\text{near }\gamma([0,1]),\qquad
 \dot\gamma(t)=X_{u(t)}(\gamma(t))\quad\text{for a.e. }t\in[0,1].
\end{equation}
\end{definition}

On an arc in the domain of a smooth local frame, the control is defined by the velocity equation in~\eqref{eq:Delta is span} with that frame.
For a geodesic the speed $|u|$ is constant, so $u\in L^\infty([0,1];\R^k)\subset L^2([0,1];\R^k)$.

\subsection{Difference moduli and Besov regularity}\label{sub: local moduli}

\begin{definition}[Difference moduli and finite differences]\label{def: difference moduli}
Let $I=[\alpha,\beta]$ and $u\in L^2(I;\R^k)$.
For $l\in\{1,2\}$, $h\in(0,|I|/4)$ and $\delta\in(0,h]$, define
\begin{equation}\label{eq: moduli}
 \begin{gathered}
 \Delta_\delta u(t)\coloneq u(t+\delta)-u(t),\qquad
 \Delta_\delta^2u\coloneq\Delta_\delta(\Delta_\delta u),\\
 \modulus_l(u,h)\coloneq\sup_{\delta\in(0,h]}
 \|\Delta_\delta^l u\|_{L^2(\alpha,\beta-l\delta)} .
 \end{gathered}
\end{equation}
The differences are evaluated where all their arguments belong to $I$.
\end{definition}

\begin{lemma}[Besov regularity is local]\label{lm: besov globalization}
Let $\gamma\colon I_0\to M$ be a Lipschitz horizontal curve, let $u$ be its control in an orthonormal frame of $\Delta$ defined on a neighborhood of $\gamma(I_0)$, and let $\theta\in(0,1)$.
Then $\gamma\in B^{1+\theta}_{2,\infty}(I_0)$ if and only if every $t_0\in I_0$ has a closed neighborhood $I$ in $I_0$ such that $\modulus_1(u|_I,h)=O(h^\theta)$ as $h\to0$.
\end{lemma}

\begin{proof}
For a smooth embedding $\iota\colon M\to\R^n$, we have $(\iota\circ\gamma)'=Fu$ and $u=(F^{\mathsf T}F)^{-1}F^{\mathsf T}(\iota\circ\gamma)'$, where the columns of $F$ are the embedded frame fields along $\gamma$; both matrices are bounded and Lipschitz.
By $\Delta_h(Gv)=G(\cdot+h)\Delta_hv+(\Delta_hG)v$, multiplication by such matrices preserves $B^\theta_{2,\infty}(I_0)$.
Membership in $B^\theta_{2,\infty}(I_0)$ is local: if $\|\Delta_hv\|_2=O(h^\theta)$ as $h\to0$ on finitely many closed intervals whose relative interiors cover $I_0$, then for $h$ below a Lebesgue number of this cover, $\|\Delta_hv\|_{L^2(I_0)}^2$ is at most the sum of the local squared norms.
The criterion does not involve $\iota$, so Definition~\ref{def: besov} does not depend on the embedding.
\end{proof}

\subsection{Transport and the bracket layers}\label{sub: transported layers}

\begin{definition}[Flow and transported layers]\label{def: transported layers}
Let $\gamma$, its reference frame $X_1,\ldots,X_k$ and its reference control $u$ be as in Definition~\ref{def: reference fields}.
For an $L^1$ control $w$ on an interval containing $s$ and $t$, write $P_s^t(w):M\to M$ for the flow of the time-dependent field $X_{w(\tau)}$ from time $s$ to time $t$; it is defined on all of $M$, since the fields $X_a$ vanish outside a compact set.
Thus $P_r^t(w)=P_s^t(w)\circ P_r^s(w)$ and $P_t^s(w)=P_s^t(w)^{-1}$.
The reference control $u$ has the flow $P_s^t(u)$, and $\mathrm{d}_qP_s^t(u)$ denotes its differential in the space variable at $q\in M$.
The \emph{transported layers} at $\gamma(1)$ are
\begin{equation}\label{eq: transported layers}
 W_0\coloneq\{0\},\qquad
 W_j\coloneq \Span\bigcup_{t\in[0,1]}\mathrm{d}_{\gamma(t)}P_t^1(u)[\Delta^j_{\gamma(t)}]\qquad(j\in\N).
\end{equation}
\end{definition}

\begin{proposition}[Adjoint equation]\label{prop: PMP and Hsu}
Let $\gamma\colon[0,1]\to M$ be an injective Lipschitz horizontal curve, and let $p$ be a nowhere-zero absolutely continuous covector along $\gamma$ with $p|_\Delta=0$.
Fix a reference frame $X_1,\ldots,X_k$ and let $u$ be the reference control of $\gamma$.
Then $(\gamma,p)$ is an abnormal lift if and only if, in local coordinates, almost everywhere
\begin{equation}\label{eq:PMP abnormal}
 \dot p(t)=-p(t)\,\mathrm{d}_{\gamma(t)}X_{u(t)}.
\end{equation}
The equivalence also holds locally for a horizontal curve and its control in a smooth frame of $\Delta$ on a neighborhood of the corresponding arc.
\end{proposition}

\begin{proof}
Put $h_a(q,p)\coloneq pX_a(q)$.
Since the $X_a(q)$ form a frame of $\Delta_q$, the differentials $\mathrm{d}h_a$ are independent and span the conormal of $\Delta^\perp=\{h_1=\cdots=h_{k}=0\}$.
The kernel condition says that $\dot p\,\mathrm{d}q-\dot\gamma\,\mathrm{d}p$ is a linear combination of the $\mathrm{d}h_a$.
Its $\mathrm{d}p$-coefficients determine the combination since the $X_a(q)$ are linearly independent.
Thus the kernel condition is equivalent to
\begin{equation}\label{eq:Hsu}
 \dot p\,\mathrm{d}q-\dot\gamma\,\mathrm{d}p=-\sum_a u_a(t)\,\mathrm{d}[pX_a(q)]
 \quad\text{almost everywhere}.
\end{equation}
The $\mathrm{d}q$-coefficients of~\eqref{eq:Hsu} are~\eqref{eq:PMP abnormal}.
The $\mathrm{d}p$-coefficients hold since $\dot\gamma=X_u(\gamma)$ almost everywhere.
The argument is local and applies on any arc lying in the domain of the frame.
\end{proof}

\begin{proposition}[Abnormality for the bracket flag]\label{prop: equiregular degree}
Let $\gamma$ be a horizontal curve on a compact interval in an equiregular sub-Riemannian manifold.
For each $j\in\N$, the abnormal lifts of $\gamma$ for $\Delta^j$ are precisely its abnormal lifts for $\Delta$ that annihilate $\Delta^j$ along $\gamma$.
\end{proposition}

\begin{proof}
By equiregularity, $\Delta^j$ is a smooth subbundle.
Locally extend a smooth frame of $\Delta$ to a frame of $\Delta^j$.
If $u$ is the control of $\gamma$ in the first frame, then $(u,0)$ is its control in the extended frame.
The two frames therefore give the same time-dependent vector field and the same adjoint equation~\eqref{eq:PMP abnormal}.
By Proposition~\ref{prop: PMP and Hsu}, a nowhere-zero solution of this equation is an abnormal covector for $\Delta^j$ exactly when it annihilates $\Delta^j$.
Since $\Delta\subseteq\Delta^j$, it then annihilates $\Delta$ as well.
\end{proof}

\begin{lemma}[Transported annihilators]\label{lm: duality}
Let $\gamma:[0,1]\to M$ be an injective Lipschitz horizontal curve with a reference control $u$, and let $W_j$ be the layers of Definition~\ref{def: transported layers}.
For each $j\in\N$, terminal evaluation identifies the abnormal covectors $p(t)$ annihilating $\Delta^j$ along $\gamma$, together with zero, with $W_j^\perp$.
If $\gamma$ has degree of abnormality $D\in\N$, then $W_D\ne T_{\gamma(1)}M$ and $W_{D+1}=T_{\gamma(1)}M$.
\end{lemma}

\begin{proof}
Solutions of the adjoint equation are transported by the dual flow:
\begin{equation}\label{eq: transported adjoint}
 p(t)\overset{\eqref{eq:PMP abnormal}}{=}(\mathrm{d}_{\gamma(t)}P_t^1(u))^*p(1).
\end{equation}
Thus $p(1)\in W_j^\perp$ precisely when $p(t)|_{\Delta^j_{\gamma(t)}}=0$ for every $t$.
For $p(1)\in W_j^\perp\setminus\{0\}$, invertibility of the flow gives $p(t)\ne0$ at every time, and $\Delta\subseteq\Delta^j$ gives $p(t)|_{\Delta}=0$.
Hence $(\gamma,p)$ is an abnormal lift by Proposition~\ref{prop: PMP and Hsu}.
The two assertions about $W_D$ and $W_{D+1}$ follow from the definition of degree of abnormality.
\end{proof}

\subsection{Graded endpoint corrections}\label{sub: graded endpoint corrections}

\begin{definition}[Graded correction data]\label{def: graded needles}
Let $\gamma:[0,1]\to M$ be an injective Lipschitz horizontal curve with degree of abnormality $D\in\N$.
Fix a reference frame, and let $u$ be the reference control of $\gamma$.
Consider a family $(t_i,Y_i,d_i)_{i=1}^{\dim M}$ consisting of
\begin{itemize}[leftmargin=*,nosep]
\item numbers $0<t_1<\cdots<t_{\dim M}<1$, called {\em sampling times},
\item integers $d_i\in\{1,\ldots,D+1\}$, called the {\em degrees of the correction},
\item fields $Y_i$ that are linear combinations of brackets of length at most $d_i$ of the frame fields.
\end{itemize}
For each $i$, put
\begin{equation}\label{eq: graded basis}
 \eta_i\coloneq\mathrm{d}_{\gamma(t_i)}P_{t_i}^1(u)[Y_i(\gamma(t_i))].
\end{equation}
Such a family constitutes {\em graded correction data} for $\gamma$ if and only if, for every $j\in\{1,\ldots,D+1\}$, the vectors $\eta_i$ with $d_i\le j$ span the layer $W_j$ of Definition~\ref{def: transported layers}.
Let $(p_1^i)$ be the dual basis of $(\eta_i)$ (see Remark~\ref{rem: needle annihilation}).
The {\em $i$-th transported covector} $p^i$ along $\gamma$ is defined by $p^i(t)\coloneq(\mathrm{d}_{\gamma(t)}P_t^1(u))^*p_1^i$ for $t\in[0,1]$.
\end{definition}

\begin{remark}[Covectors for the projection estimates]\label{rem: needle annihilation}
The $\dim M$ vectors in~\eqref{eq: graded basis} span $W_{D+1}=T_{\gamma(1)}M$ by Definition~\ref{def: graded needles} and Lemma~\ref{lm: duality}.
Thus $(\eta_i)$ forms a basis of $T_{\gamma(1)}M$ and $(p_1^i)$ forms a basis of $T^*_{\gamma(1)}M$.
For every $j\in\{1,\ldots,D+1\}$, the vectors $\eta_i$ with $d_i\in\{1,\ldots,j\}$ form a basis of $W_j$ since they span $W_j$ and are linearly independent.
Hence $p_1^i$ annihilates $W_{d_i-1}$, and~\eqref{eq: transported layers} gives
\begin{equation}\label{eq: needle annihilation}
 p^i(t)|_{\Delta^{d_i-1}_{\gamma(t)}}=0\qquad(t\in[0,1]).
\end{equation}
\end{remark}

\begin{lemma}\label{lm: graded needles}
Let $\gamma:[0,1]\to M$ be an injective Lipschitz horizontal curve in a sub-Riemannian manifold and let $D\in\N$ be its degree of abnormality.
Fix a reference frame as in Definition~\ref{def: reference fields}.
For every $t_0\in[0,1]$ there exist graded correction data as in Definition~\ref{def: graded needles} with all sampling times $t_i\ne t_0$.
\end{lemma}

\begin{proof}
By~\eqref{eq: transported layers}, a basis of each layer can be obtained by extending a basis of the preceding layer with transported bracket evaluations.
The fields $X_1,\ldots,X_k$ span $\Delta$ in the neighborhood of $\gamma([0,1])$, so their brackets of length at most $j$ span $\Delta^j$ there.
Moving a chosen evaluation time keeps its vector in the same layer and varies it continuously.
Since independence is open, the times can be perturbed successively to lie in $(0,1)\setminus\{t_0\}$ and to be mutually distinct.
Lemma~\ref{lm: duality} gives $W_{D+1}=T_{\gamma(1)}M$.
Finally, we relabel the triples so that the sampling times are in increasing order.
\end{proof}

\begin{remark}[Length of an inserted flow]\label{rem: graded ball box}
For each field $Y_i$ in the correction data, the ball--box estimate gives
\begin{equation}\label{eq: graded BB}
 d_{sr}(y,e^{s_iY_i}y)\le C|s_i|^{1/d_i}
\end{equation}
for $y$ near the sampling point and $|s_i|$ small.
The bound is uniform on compact neighborhoods, including points of nonconstant growth~\cite{NagelSteinWainger1985,Jean2014}.
\end{remark}

\subsection{Exact correction and its length}\label{sub: exact correction}

\begin{definition}[Perturbed endpoint map, endpoint defect, and derivative defect]\label{def: perturbed endpoint}
Let $\gamma:[0,1]\to M$ be an injective Lipschitz horizontal curve with degree of abnormality $D\in\N$. Fix a reference frame, the reference control $u$ and graded correction data as in Definitions~\ref{def: reference fields} and~\ref{def: graded needles}.
Let $I\coloneq[\alpha,\beta]\subseteq[0,1]$ be a closed interval with no sampling time in its interior, i.e., $I\subseteq[t_m,t_{m+1}]$ for some $m\in\{0,\ldots,\dim M\}$, where in this definition $t_0\coloneq0$ and $t_{\dim M+1}\coloneq1$.
For $v\in L^2(I;\R^k)$ and $s=(s_i)_{i=1}^{\dim M}\in\R^{\dim M}$, denote by $\mathcal E(s,v)$ the endpoint obtained from $\gamma(0)$ by replacing $u$ by $u+v$ on $I$ and inserting $e^{s_iY_i}$ at $t_i$ in time order:
\begin{multline*}
 \mathcal E(s,v)=\Big(P_{t_{\dim M}}^1(u)\circ e^{s_{\dim M}Y_{\dim M}}\circ P_{t_{\dim M-1}}^{t_{\dim M}}(u)\circ\cdots\\
 \cdots\circ P_\beta^{t_{m+1}}(u)\circ P_\alpha^\beta(u+v)\circ P_{t_m}^\alpha(u)\circ\cdots\\
 \cdots\circ P_{t_1}^{t_2}(u)\circ e^{s_1Y_1}\circ P_0^{t_1}(u)\Big)(\gamma(0)).
\end{multline*}
When $m=0$, the composition starts at $\gamma(0)$ with $P_0^\alpha(u)$, and when $m=\dim M$, it ends with $P_\beta^1(u)$.
For fixed $v$, $\partial_1\mathcal E(s,v)$ denotes the differential of $s\mapsto\mathcal E(s,v)$ at $s$.

Choose local coordinates near $\gamma(1)$ whose coordinate vectors there are the $\eta_i$ of~\eqref{eq: graded basis}.
In these coordinates, for $v$ sufficiently small, put
\begin{align}
 \zeta&\coloneq\mathcal E(0,v)-\gamma(1),\label{eq: endpoint defect}\\
 \kappa&\coloneq\|\partial_1\mathcal E(0,v)-\partial_1\mathcal E(0,0)\|.\label{eq: derivative defect}
\end{align}
\end{definition}

\begin{lemma}[Exact endpoint correction]\label{lm: end point map compensate}
Let $\gamma:[0,1]\to M$ be an injective Lipschitz horizontal curve with degree of abnormality $D\in\N$ in a sub-Riemannian manifold.
Choose a reference frame, graded correction data and an interval $I$ as in Definition~\ref{def: perturbed endpoint}.
For every $v\in L^2(I;\R^k)$ of sufficiently small norm, there exists $s=s(v)\in\R^{\dim M}$ such that
\begin{equation}\label{eq: inverse bounds}
 \mathcal E(s,v)=\gamma(1),\qquad |s|\le2|\zeta|,\qquad |s_i+\zeta_i|\le C(\kappa+|\zeta|)|\zeta|,
\end{equation}
where $\zeta$ and $\kappa$ are defined in~\eqref{eq: endpoint defect} and~\eqref{eq: derivative defect} in a coordinate chart near $\gamma(1)$ adapted to the $\eta_i$.
\end{lemma}

\begin{proof}
The endpoint map is smooth~\cite{ABB2020}.
The columns of $\partial_1\mathcal E(0,0)$ are the vectors $\eta_i$ of~\eqref{eq: graded basis}, so this derivative is the identity in the chosen coordinates.
The implicit function theorem gives $s(v)$ tending to zero with $v$.
Taylor expansion in $s$ at $(0,v)$ gives
\[
 |s+\zeta|\le\kappa|s|+C|s|^2.
\]
For small $v$ the sum $\kappa+C|s|$ is at most $1/2$, which gives the first inequality in~\eqref{eq: inverse bounds}.
Substituting the first inequality gives the second one.
\end{proof}

\subsection{The length comparison}\label{sub: length comparison}

\begin{lemma}[Energy saving and correction length]\label{lm: key geometry estimate}
Let $\gamma:[0,1]\to M$ be a geodesic with positive degree of abnormality in a sub-Riemannian manifold.
Choose a reference frame, the reference control $u$, graded correction data and an interval $I$ as in Definition~\ref{def: perturbed endpoint}.
Let $\widetilde u\in L^2(I;\R^k)$ and $s\in\R^{\dim M}$.
If $\|\widetilde u-u\|_{L^2(I)}$ and $|s|$ are sufficiently small and $\mathcal E(s,\widetilde u-u)=\gamma(1)$, then
\begin{equation}\label{eq: graded key estimate}
 \|u\|_{L^2(I)}^2-\|\widetilde u\|_{L^2(I)}^2
 \le C\sum_i |s_i|^{1/d_i}.
\end{equation}
\end{lemma}

\begin{proof}
Let $c$ be the speed of $\gamma$.
For small $|s|$ and $\|\widetilde u-u\|_{L^2(I)}$, the curve defining $\mathcal E(s,\widetilde u-u)$ stays in the neighborhood of $\gamma([0,1])$ where $X_1,\ldots,X_k$ form an orthonormal frame.
Outside the inserted flows it is horizontal, with total length $c(1-|I|)+\int_I|\widetilde u|\,\mathrm{d}t$.
Join the ends of each inserted flow by a horizontal curve of length at most $C|s_i|^{1/d_i}$ by Remark~\ref{rem: graded ball box}.
Minimality gives $c|I|-\int_I|\widetilde u|\,\mathrm{d}t\le C\sum_i|s_i|^{1/d_i}$.
Since $|u|=c$ and $2c|\widetilde u|\le c^2+|\widetilde u|^2$, we obtain
\begin{align*}
 \|u\|_{L^2(I)}^2-\|\widetilde u\|_{L^2(I)}^2
 &\le 2c\left(c|I|-\int_I|\widetilde u|\,\mathrm{d}t\right)\\
 &\le C\sum_i|s_i|^{1/d_i}.
\end{align*}
\end{proof}

\section{Replacing a control while preserving its signed areas}\label{sec: r4 compression}

In this section we state and prove Lemma~\ref{lm: r4 compression}, a purely analytic statement about controls in $L^2([0,1];\R^k)$.
It replaces a control $u$ by a control $\widetilde u$ with the same time moments up to a given degree and the same second iterated integrals, whose energy is smaller by at least a fixed multiple of the energy of the second differences of $u$, up to a small error.
In Section~\ref{sec: bootstrap} this replacement is applied on each cell of a short interval, where the preserved moments and iterated integrals keep the resulting displacement of the endpoint small.

\subsection{The replacement lemma}\label{sub: moment and area constraints}

\begin{lemma}[Energy-saving replacement]\label{lm: r4 compression}
There is an absolute constant $c>0$ such that for $k,\,N\in\N$ there is $\tau_0=\tau_0(k,N)\in(0,1/4)$ with the following property.
Let $u\in L^2([0,1];\R^k)$ have mean $m\coloneq\int_0^1u(t)\,\mathrm{d}t$, and let $\tau\in(0,\tau_0)$.
Then there exists $\widetilde u\in L^2([0,1];\R^k)$ satisfying the following.
\begin{enumerate}[label=\textup{(\roman*)},ref=\textup{(\roman*)}]
\item\label{it: replacement saving}
The energy saving satisfies
\begin{equation}\label{eq: replacement saving}
 \|u\|_2^2-\|\widetilde u\|_2^2
 \ge \max\big\{0,\ c\|\Delta_{\tau}^2u\|_{L^2(0,1-2\tau)}^2
                    -\tau^3\|u-m\|_2^2\big\}.
\end{equation}
\item\label{it: replacement moments}
The time moments through degree $N$ and the second iterated integrals are preserved:
\begin{align}
 \int_0^1 t^j\widetilde u(t)\,\mathrm{d}t
 &=\int_0^1 t^j u(t)\,\mathrm{d}t
 &&(j\in\{0,\ldots,N\}),\label{eq: matched moments}\\
 \int_{0<s<t<1}\widetilde u_i(s)\widetilde u_l(t)\,\mathrm{d}s\,\mathrm{d}t
 &=\int_{0<s<t<1}u_i(s)u_l(t)\,\mathrm{d}s\,\mathrm{d}t
 &&(i,l\in\{1,\ldots,k\}).\label{eq: matched iterated integrals}
\end{align}
\item\label{it: replacement affine}
For every $q\in\N$, linear map $\Lambda:\R^k\to\R^q$ and affine map $Q:[0,1]\to\R^q$,
\begin{equation}\label{eq: affine replacement}
 \|\Lambda(\widetilde u-m)-Q\|_2\le2\|\Lambda(u-m)-Q\|_2.
\end{equation}
\end{enumerate}
\end{lemma}

The rest of Section~\ref{sec: r4 compression} is devoted to the proof of Lemma~\ref{lm: r4 compression}.
A reader who accepts Lemma~\ref{lm: r4 compression} may skip to Section~\ref{sec: bootstrap}.

\subsection{Area lost under polynomial truncation}\label{sub: restoration proof}

\begin{definition}[Signed-area matrix and primitive operator $J$]\label{def: signed area}
Define the operator $J$ on $L^2(0,1)$ by
\begin{equation}\label{eq: area operator}
 Jf(t)\coloneq\int_0^t f(s)\,\mathrm{d}s-\tfrac12\int_0^1f(s)\,\mathrm{d}s .
\end{equation}
The \emph{signed-area matrix} of $v\in L^2([0,1];\R^k)$ has entries
\begin{align}
 \mathcal A(v)_{il}&\coloneq\langle Jv_i,v_l\rangle\label{eq: area pairing}\\
 &\overset{\eqref{eq: area operator}}{=}
 \int_{0<s<t<1}v_i(s)v_l(t)\,\mathrm{d}s\,\mathrm{d}t
 -\tfrac12\Big(\int_0^1 v_i(s)\,\mathrm{d}s\Big)\Big(\int_0^1 v_l(t)\,\mathrm{d}t\Big).\notag
\end{align}
\end{definition}

\begin{lemma}[Area lost under truncation]\label{lm: area high modes}
Let $J$ be the operator of Definition~\ref{def: signed area}.
Let $\Pi_0$ be the orthogonal projection onto the constants in $L^2(0,1)$.
For each $\nu\in\N$, let $\Pi_\nu$ denote the orthogonal projection in $L^2(0,1)$ onto the space of polynomials of degree at most $\nu$.
For $\nu\in\N$, define the skew form on $L^2(0,1)$ by
\begin{equation}\label{eq: tail skew form}
 \Omega_\nu(f,g)\coloneq \langle Jf,g\rangle-\langle J\Pi_\nu f,\Pi_\nu g\rangle .
\end{equation}
It depends only on $(\mathbb I-\Pi_{\nu-1})f$ and $(\mathbb I-\Pi_{\nu-1})g$, and
\begin{equation}\label{eq: tail area norm}
 |\Omega_\nu(f,g)|
 \le 3\|J(\mathbb I-\Pi_{\nu-1})\|\|(\mathbb I-\Pi_{\nu-1})f\|_2\|(\mathbb I-\Pi_{\nu-1})g\|_2 .
\end{equation}
Moreover $\|J(\mathbb I-\Pi_\nu)\|$ is nonincreasing in $\nu$ and tends to $0$ as $\nu\to\infty$.
\end{lemma}

\begin{proof}
The kernel $\mathbf1_{\{s<t\}}-\tfrac12$ is square integrable and antisymmetric, so $J$ is compact and skew-adjoint.
The operator $J$ maps the range of $\Pi_{\nu-1}$ into that of $\Pi_\nu$, as integration raises the degree by at most one.
Expand~\eqref{eq: tail skew form} to see that $\Omega_\nu$ vanishes if either argument is in the range of $\Pi_{\nu-1}$.
Indeed, if $f=\Pi_{\nu-1}f$, then $\Omega_\nu(f,g)=\langle Jf,(\mathbb I-\Pi_\nu)g\rangle=0$, and skew-symmetry handles the other argument.

For $f,g$ orthogonal to the range of $\Pi_{\nu-1}$, the terms in the expansion are
\[
 \Omega_\nu(f,g)=
 \langle J\Pi_\nu f,(\mathbb I-\Pi_\nu)g\rangle
 -\langle (\mathbb I-\Pi_\nu)f,J\Pi_\nu g\rangle
 +\langle J(\mathbb I-\Pi_\nu)f,(\mathbb I-\Pi_\nu)g\rangle.
\]
In each pairing, the input to $J$ lies in the range of $\mathbb I-\Pi_{\nu-1}$.
The two inputs to the pairing before applying $J$ have norms bounded by the corresponding polynomial tails of $f$ and $g$.
The three bounds by the Cauchy--Schwarz inequality give~\eqref{eq: tail area norm}.

Density of polynomials gives $(\mathbb I-\Pi_\nu)f\to0$ for every $f$.
Since $\|\mathbb I-\Pi_\nu\|\le1$, the convergence is uniform on compact subsets, by a finite covering by balls.
Apply this to the closure of the image under $J$ of the unit ball.
Skew-adjointness gives $\|J(\mathbb I-\Pi_\nu)\|=\|(\mathbb I-\Pi_\nu)J\|\to0$.
Finally, $\mathbb I-\Pi_{\nu+1}=(\mathbb I-\Pi_\nu)(\mathbb I-\Pi_{\nu+1})$ and $\|\mathbb I-\Pi_{\nu+1}\|\le1$, so $\|J(\mathbb I-\Pi_{\nu+1})\|\le\|J(\mathbb I-\Pi_\nu)\|$.
\end{proof}

\subsection{Realizing a skew form with prescribed orthogonality}\label{sub: area realization}

\begin{lemma}[Restoring the area]\label{lm: area restoration}
Let $k,b\in\N\cup\{0\}$ and let $J$ be as in Definition~\ref{def: signed area}.
Suppose that $V$ is a linear subspace of $L^2(0,1)$ of dimension at most $b$ and that $E$ is a Euclidean space of dimension at most $k$.
For every skew form $\Omega$ on $E$, there exists a linear map $R:E\to V^\perp$ such that
\begin{equation}\label{eq: realized area}
 \langle JRx,Ry\rangle=\Omega(x,y)\quad(x,y\in E),
 \qquad \|R\|^2\le C_{k,b}\|\Omega\|
\end{equation}
for a constant $C_{k,b}$ depending only on $k$ and $b$.
\end{lemma}

\begin{proof}
If $\Omega=0$, take $R=0$.
Otherwise, choose an orthonormal basis in which its nonzero blocks have the form $\Omega(e_a,f_a)=\omega_a$, with $\omega_a\in(0,\|\Omega\|]$.
There are at most $\lfloor k/2\rfloor$ such blocks.

The operator $J$ is injective.
By compactness and skew-adjointness, the spectral theorem applied to its complexification gives an orthogonal decomposition into real two-dimensional invariant planes.
Each plane comes from a pair of nonzero conjugate eigenvalues, and $J$ acts on it as a nonzero multiple of a quarter turn.
Order the planes by decreasing singular value of $J$ and group the first $(b+1)\lfloor k/2\rfloor$ planes into mutually orthogonal sums $F_a$ of $b+1$ planes each.
The least of the selected singular values bounds $\|J\phi\|_2$ from below on the unit sphere of every $F_a$ and depends only on $k$ and $b$.

The conditions $\phi_a\perp V$ and $J\phi_a\perp V$ impose at most $2b$ linear equations on $F_a$, which has dimension $2b+2$.
Choose a unit solution $\phi_a$ and put $\psi_a\coloneq J\phi_a/\|J\phi_a\|_2$.
The vectors $\phi_a,\psi_a$ are orthogonal by skew-adjointness.
Vectors from distinct blocks have zero inner product and zero $J$-pairing by invariance of the subspaces.
Map $e_a,f_a$ to $\phi_a,\psi_a$, respectively, each multiplied by $(\omega_a/\|J\phi_a\|_2)^{1/2}$, and map the kernel of $\Omega$ to zero.
This gives the required pairing and norm bound.
\end{proof}

\subsection[Proof of the replacement lemma]{Proof of Lemma~\ref{lm: r4 compression}}\label{sub: replacement proof}

\begin{proof}
Put $\hat N\coloneq\lfloor\tau^{-1/8}\rfloor$ and $\sigma\coloneq\|u-m\|_2$.

\emph{The polynomial case.}
Suppose first that $u$ is a polynomial of degree at most $2\hat N$.
The $L^2$ Markov inequality on $[0,1]$ gives $\|p'\|_2\le C d^2\|p\|_2$ for a polynomial of degree at most $d$, with the same constant for vector-valued polynomials by summing the squared inequalities for their components.
Writing $\Delta_\tau^2(u-m)$ as a double integral of $(u-m)''$ and applying this inequality twice gives
\begin{equation}\label{eq: markov second difference}
 \|\Delta_\tau^2u\|_{L^2(0,1-2\tau)}\le\tau^2\|(u-m)''\|_2\le C_0\hat N^4\tau^2\sigma\le C_0\tau^{3/2}\sigma
\end{equation}
with an absolute constant $C_0$.
Hence $c\|\Delta_\tau^2u\|_{L^2(0,1-2\tau)}^2\le \tau^3\sigma^2$ whenever $cC_0^2\le 1$, which holds for the constant $c$ chosen below.
Then the right side of~\eqref{eq: replacement saving} vanishes, and $\widetilde u\coloneq u$ satisfies the lemma.

In the general case, either $\widetilde u\coloneq u$ suffices or we keep a polynomial part $\Pi_\nu u$ with $\nu\in\{\hat N+1,\ldots,2\hat N\}$ and compensate the lost area by a small correction.
Here $\Pi_\nu$ is the projection of Lemma~\ref{lm: area high modes}; for vector-valued functions we apply $\Pi_\nu$ componentwise.
The polynomial part is handled by~\eqref{eq: markov second difference}, and the second differences of the rest are controlled by its energy.

\emph{Setup.}
Let $b\coloneq N+2k+5$ and let $C_{k,b}$ be the constant of Lemma~\ref{lm: area restoration}.
By Lemma~\ref{lm: area high modes}, $\|J(\mathbb I-\Pi_\nu)\|\to0$ as $\nu\to\infty$, and $\hat N\sim\tau^{-1/8}$ as $\tau\downarrow0$.
We may therefore choose $\tau_0(k,N)\in(0,1/4)$ such that every $\tau\in(0,\tau_0)$ satisfies
\begin{equation}\label{eq: cutoff threshold}
 \hat N\ge N+2,\qquad 3C_{k,b}\|J(\mathbb I-\Pi_{\hat N})\|\le\tfrac14,\qquad 2^{-\hat N}\le \tau^3.
\end{equation}
Let $T_\nu\coloneq\|(\mathbb I-\Pi_\nu)u\|_2^2$ be the energy of the modes of degree greater than $\nu$.
It is nonincreasing in $\nu$, and $T_\nu\le\sigma^2$ for $\nu\in\N$.

\emph{Step 1. The tail controls the second differences.}
Split $u-m=\Pi_{2\hat N}(u-m)+(\mathbb I-\Pi_{2\hat N})u$.
The first part is a polynomial of degree at most $2\hat N$ and norm at most $\sigma$, so~\eqref{eq: markov second difference} applies to it.
On the second part, $\Delta_\tau^2$ has norm at most $4$ from $L^2(0,1)$ to $L^2(0,1-2\tau)$.
Hence, with $C_1\coloneq2\max\{C_0^2,16\}$,
\begin{equation}\label{eq: second difference tail}
 \|\Delta_\tau^2u\|_{L^2(0,1-2\tau)}^2\le C_1\big(T_{2\hat N}+\tau^3\sigma^2\big).
\end{equation}
Put $c\coloneq1/(2C_1)$; then $cC_0^2\le 1$.
By~\eqref{eq: second difference tail}, the quantity $\tfrac12\big(T_{2\hat N}-\tau^3\sigma^2\big)$ bounds $c\|\Delta_\tau^2u\|_{L^2(0,1-2\tau)}^2-\tau^3\sigma^2$ from above.
It suffices to prove
\begin{equation}\label{eq: truncated energy}
 \|u\|_2^2-\|\widetilde u\|_2^2\ge\max\big\{0,\ \tfrac12\big(T_{2\hat N}-\tau^3\sigma^2\big)\big\}.
\end{equation}
Now we find $\widetilde u$ that satisfies~\eqref{eq: truncated energy}, keeps the moments and the areas as in~\ref{it: replacement moments}, and satisfies~\ref{it: replacement affine}.

\emph{Step 2. Construction of $\widetilde u$.}
If $T_\nu<\frac12T_{\nu-1}$ for every $\nu\in\{\hat N+1,\ldots,2\hat N\}$, then $T_{2\hat N}<2^{-\hat N}T_{\hat N}\le\tau^3\sigma^2$, so the right side of~\eqref{eq: truncated energy} vanishes and $\widetilde u\coloneq u$ works.
Otherwise, fix $\nu\in\{\hat N+1,\ldots,2\hat N\}$ with $T_\nu\ge\frac12T_{\nu-1}$.
We keep $\Pi_\nu u$, cut $(\mathbb I-\Pi_\nu)u$, and compensate the area as follows.
Let $U$ be the span of $u_1,\ldots,u_k$ and the affine functions, and let $V$ be the span of $1,t,\ldots,t^N$, $\Pi_\nu U$ and $J\Pi_\nu U$, so $\dim V\le b$.
On $E\coloneq(\mathbb I-\Pi_{\nu-1})U$, the skew form $\Omega_\nu$ has norm at most $3\|J(\mathbb I-\Pi_{\hat N})\|$ by Lemma~\ref{lm: area high modes}, since $\nu-1\ge \hat N$.
Since $\nu\ge2$, the projection $\mathbb I-\Pi_{\nu-1}$ annihilates the affine functions in $U$, so $\dim E\le k$.
Lemma~\ref{lm: area restoration} and~\eqref{eq: cutoff threshold} give $R\colon E\to V^\perp$ with $\|R\|\le\frac12$ and $\langle JRx,Ry\rangle=\Omega_\nu(x,y)$ for $x,y\in E$.
Consider the linear map
\[
 \Phi\coloneq\Pi_\nu+R(\mathbb I-\Pi_{\nu-1})\colon U\to L^2(0,1),
\]
and put $\widetilde u\coloneq \Phi u$, with $\Phi$ acting componentwise.
For $x\in U$, the functions $\Pi_\nu x$ and $J\Pi_\nu x$ lie in $V$, while $R$ takes values in $V^\perp$.
The map $\Phi$ has the following properties for $x,y\in U$.
\begin{enumerate}[label=\textup{(\alph*)}]
\item $\Phi$ is the identity on affine functions, since $\nu\ge2$.
\item $\Phi$ preserves the moments $\langle t^j,\cdot\rangle$ for $j\in\{0,\ldots,N\}$, since $\nu>N$.
\item The map $\Phi$ preserves $\langle J\cdot,\cdot\rangle$.
Skew-adjointness moves $J$ to the polynomial input in each mixed term, which then pairs an element of $V$ with one of $V^\perp$.
By the choice of $R$, Lemma~\ref{lm: area high modes} and~\eqref{eq: tail skew form}, the two remaining terms add to
$\langle J\Pi_\nu x,\Pi_\nu y\rangle+\Omega_\nu(x,y)=\langle Jx,y\rangle$.
\item $\|\Phi x\|_2^2\le\|\Pi_\nu x\|_2^2+\frac14\|(\mathbb I-\Pi_{\nu-1})x\|_2^2$ by orthogonality. In particular $\|\Phi\|\le2$.
\end{enumerate}
By (b) and (c), $\widetilde u$ has the moments and the signed-area matrix of $u$, hence its second iterated integrals by~\eqref{eq: area pairing}, as required in~\ref{it: replacement moments}.
By (a) and linearity, $\Lambda(\widetilde u-m)-Q=\Phi\big(\Lambda(u-m)-Q\big)$, so~\ref{it: replacement affine} follows from (d) and $\|\Phi\|\le2$.
By (d),
\[
 \|u\|_2^2-\|\widetilde u\|_2^2\ge T_\nu-\tfrac14T_{\nu-1}\ge\tfrac12T_\nu\ge\tfrac12T_{2\hat N},
\]
which gives~\eqref{eq: truncated energy} and proves the lemma.
\end{proof}

\section{From a local replacement to regularity}\label{sec: bootstrap}

In this section we prove Theorem~\ref{thm: main}.
Lemma~\ref{lm: besov globalization} reduces the Besov bound to first-difference estimates on short intervals.
To obtain them, we divide a short interval into cells of equal length, replace the control on each cell using Lemma~\ref{lm: r4 compression}, and restore the endpoint with the graded corrections of Section~\ref{sec: needles}.
Comparing the energy saved by the replacements with the length of the correction bounds the second differences of the control (Lemma~\ref{lm: second difference comparison}), and Marchaud's inequality turns this into the first-difference bound of Lemma~\ref{lm: first difference bound}.

\subsection{Cells and their replacement}\label{sub: cells}

\begin{definition}[Cell replacement data and cell replacements]\label{def: cell replacement}
Let $\gamma\colon[0,1]\to M$ be an injective Lipschitz horizontal curve in a sub-Riemannian manifold.
A choice of {\em cell replacement data} for $\gamma$ consists of
\begin{itemize}[leftmargin=*,nosep]
\item a reference frame $X_1,\ldots,X_k$ for $\gamma$ as in Definition~\ref{def: reference fields},
\item a closed interval $I=[\alpha,\beta]\subseteq[0,1]$,
\item a number $\tau\in(0,\tau_0(k,5))$, where $\tau_0(k,5)$ is as in Lemma~\ref{lm: r4 compression},
\item $n$ intervals $I_j\coloneq[b_j,b_j+\ell]\subseteq I$, with $n\in\N$, with disjoint interiors, numbered in increasing order of time, where $\ell\in(0,|I|/4)$.
\end{itemize}
We call the interval $I_j$ the $j$-th {\em cell}, $n$ the {\em number of cells} and $\ell$ the {\em cell length}.

Let $u$ be the reference control of $\gamma$ in the chosen frame.
Define the {\em rescaled controls} $u_j$, their {\em means} $m_j$, the {\em standard deviations} $\sigma_j$ and the {\em aggregate deviation} $\sigma\ge0$ by
\begin{equation}\label{eq: cell quantities}
 \begin{gathered}
 u_j(t)\coloneq u(b_j+\ell t)\quad(t\in[0,1]),\qquad m_j\coloneq\int_0^1u_j(t)\,\mathrm{d}t,\\
 \sigma_j\coloneq\|u_j-m_j\|_2,\qquad \sigma^2\coloneq\sum_{j=1}^n \ell\sigma_j^2 .
 \end{gathered}
\end{equation}
For each $j$, choose a control $\widetilde u_j$ given by Lemma~\ref{lm: r4 compression} applied to $u_j$, $\tau$, and $N=5$.
Define $v\in L^2(I;\R^k)$ by
\[
 v(b_j+\ell t)\coloneq\widetilde u_j(t)-u_j(t)\qquad\text{for a.e. }t\in[0,1]
\]
on each cell and set $v\coloneq0$ elsewhere in $I$.
Any $v$ obtained in this way is called a {\em cell replacement}.

Given a cell replacement $v$, put $\widetilde u\coloneq u+v$, extending $v$ by zero outside $I$.
The {\em relative flow} associated with $v$ on the $j$th cell is defined as the diffeomorphism
\begin{equation}\label{eq: relative cell flow}
 R_j\coloneq P_{b_j+\ell}^{b_j}(u)\circ P_{b_j}^{b_j+\ell}(\widetilde u),
\end{equation}
where $P$ is as in Definition~\ref{def: transported layers}.
\end{definition}

\begin{remark}[Size of a cell replacement]\label{rem: cell replacement size}
Let $v$ be a cell replacement as in Definition~\ref{def: cell replacement}.
Estimate~\eqref{eq: replacement saving} gives $\|\widetilde u_j\|_2\le\|u_j\|_2$.
Since $\widetilde u_j$ and $u_j$ have the same mean $m_j$ by~\eqref{eq: matched moments}, we get $\|\widetilde u_j-m_j\|_2^2\le\|u_j-m_j\|_2^2=\sigma_j^2$.
So $\|\widetilde u_j-u_j\|_2\le2\sigma_j$ on each cell, and summing over the cells gives $\|v\|_{L^2(I)}\le2\sigma$.

We claim that
\begin{equation}\label{eq: comparison variance}
 \sigma\le\modulus_1(u|_I,\ell).
\end{equation}
Indeed, writing each variance as a double integral and setting $\delta=t-s$, we obtain
\begin{align*}
 \sigma^2
 &\overset{\eqref{eq: cell quantities}}{=}\sum_j\int_{I_j}|u(t)-m_j|^2\,\mathrm{d}t
 =\frac1\ell\sum_j\iint_{\substack{s<t\\s,t\in I_j}}|u(t)-u(s)|^2\,\mathrm{d}s\,\mathrm{d}t\\
 &=\frac1\ell\int_0^\ell\sum_j\int_{b_j}^{b_j+\ell-\delta}
 |\Delta_\delta u(s)|^2\,\mathrm{d}s\,\mathrm{d}\delta\\
 &\le\frac1\ell\int_0^\ell\|\Delta_\delta u\|_{L^2(\alpha,\beta-\delta)}^2\,\mathrm{d}\delta
 \overset{\eqref{eq: moduli}}{\le}\modulus_1(u|_I,\ell)^2,
\end{align*}
where the first inequality follows since, for each $\delta\in(0,\ell)$, the intervals $[b_j,b_j+\ell-\delta]$ have disjoint interiors and are contained in $[\alpha,\beta-\delta]$.

The right side of~\eqref{eq: comparison variance} tends to zero with $\ell$ by continuity of translations in $L^2$.
Hence $\|v\|_{L^2(I)}$ tends to zero with $\ell$, uniformly in the cells, in $\tau$ and in the choice of $v$.
\end{remark}

\subsection{Displacement on one cell}\label{sec: r4 endpoint}

In Sections~\ref{sec: r4 endpoint} and~\ref{sub: composition}, we use a fixed chart whose domain contains $\gamma(I)$ and take norms of maps on a fixed compact neighborhood of $\gamma(I)$ in the chart.
In Lemmas~\ref{lm: comparison cell} and~\ref{lm: comparison endpoint}, the constants $C$ may depend on the speed $\|u\|_\infty$ of the geodesic but are independent of the number, length and positions of the cells, of $\tau$ and of the choice of cell replacement.

For a control $y\in L^1([a_0,a_1];\R^k)$ and a smooth function $\varphi$ on the chart, the pullback by the flow $P_{a_0}^{a_1}(\ell y)$ of $\ell X_{y(t)}$ has the formal Volterra series (see~\cite{AgrachevSachkov2004})
\begin{equation}\label{eq: volterra series}
 \varphi\mathbin{\circ} P_{a_0}^{a_1}(\ell y)\sim\varphi+\sum_{\nu\in\N}\ell^\nu\int_{a_0<t_1<\cdots<t_\nu<a_1}\big(X_{y(t_1)}\circ\cdots\circ X_{y(t_\nu)}\big)\varphi\,\mathrm{d}t_1\cdots\mathrm{d}t_\nu ,
\end{equation}
whose term of order $\nu$ is homogeneous of degree $\nu$ in $y$.

\begin{definition}[Truncated tensor algebra, Lie layers, chronological exponential, and evaluation map]\label{def: free model}
Let $X_1,\ldots,X_k$ be a reference frame as in Definition~\ref{def: reference fields}, and fix a control $y\in L^1([a_0,a_1];\R^k)$.
We record the terms of~\eqref{eq: volterra series} through degree six in the \emph{truncated tensor algebra}
\[
 \mathfrak T\coloneq
 \bigoplus_{\nu=0}^{\infty}(\R^k)^{\otimes\nu}
 \Big/\bigoplus_{\nu=7}^{\infty}(\R^k)^{\otimes\nu}.
\]
We identify each class with its representative of degree at most six.
Multiplication in $\mathfrak T$ is the tensor product followed by truncation.
The elements with constant term $1$ form a group $\mathfrak T_1$.

For $\nu\in\N$, let $\mathfrak L_\nu\subset(\R^k)^{\otimes\nu}$ be the span of all brackets of length $\nu$ in the full tensor algebra, where $[a,b]\coloneq a\otimes b-b\otimes a$.
In $\mathfrak T$ we use $\mathfrak L\coloneq\bigoplus_{\nu=1}^6\mathfrak L_\nu$.
The \emph{formal chronological exponential} of $y$ is $S(y)\coloneq1+\sum_{\nu=1}^6S_\nu(y)\in\mathfrak T_1$, where
\[
 S_\nu(y)\coloneq\int_{a_0<t_1<\cdots<t_\nu<a_1}y(t_1)\otimes\cdots\otimes y(t_\nu)\,\mathrm{d}t_1\cdots\mathrm{d}t_\nu\in(\R^k)^{\otimes\nu}\quad(\nu\in\N).
\]
We put $S_0(y)\coloneq1$ and write $[a]_\nu$ for the homogeneous component of degree $\nu$ of a tensor $a$.

Let $\Diff$ be the space of differential operators on the chart.
The linear map $w\mapsto X_w$ extends to the linear \emph{evaluation map}
\[
 \ev_X\colon\bigoplus_{\nu\ge0}(\R^k)^{\otimes\nu}\to\Diff,\qquad \ev_X(w_1\otimes\cdots\otimes w_\nu)\coloneq X_{w_1}\circ\cdots\circ X_{w_\nu}.
\]
We set $\ev_X(1)\coloneq\mathrm{Id}$ and evaluate elements of $\mathfrak T$ on their representatives of degree at most six.
For homogeneous tensors whose degrees add up to at most six, $\ev_X$ preserves products and commutators.
\end{definition}
The term of order $\nu$ in~\eqref{eq: volterra series} is $\ell^\nu\ev_X(S_\nu(y))\varphi$.
For $\nu\in\{1,\ldots,6\}$, the map $\ev_X$ takes $\mathfrak L_\nu$ to vector fields that are combinations of frame brackets of length $\nu$.
These fields take values in $\Delta^\nu$ (see~\eqref{def: bracket flag}).
We use four general facts about the tensors of Definition~\ref{def: free model}.
\begin{enumerate}[label=\textup{(S\arabic*)},ref=\textup{(S\arabic*)}]
\item\label{it: chen}
\emph{Composition.} Splitting the simplex shows that $S(y*y')=S(y)S(y')$ for a concatenation $y*y'$ of controls on $[a_0,a_1]$ and $[a_1,a_2]$, the free form of $P_{a_0}^{a_2}(\ell(y*y'))=P_{a_1}^{a_2}(\ell y')\circ P_{a_0}^{a_1}(\ell y)$.
For controls given on the same interval, we translate the second interval to start where the first ends.
Reversing time in the equation $\frac{\mathrm{d}}{\mathrm{d}t}S(y|_{[a_0,t]})=S(y|_{[a_0,t]})\,y(t)$ shows that the reversed negative $\bar y(t)\coloneq-y(a_0+a_1-t)$ has $S(\bar y)=S(y)^{-1}$, the free form of $P_{a_0}^{a_1}(\ell\bar y)=P_{a_0}^{a_1}(\ell y)^{-1}$.
Fixing the earliest time and integrating over the remaining simplex gives $S_\nu(y)=\int_{a_0}^{a_1}y(t)\otimes S_{\nu-1}(y|_{[t,a_1]})\,\mathrm{d}t$.
\item\label{it: lie}
\emph{Logarithm.} On $\mathfrak T_1$, $\log(1+a)\coloneq\sum_{\nu=1}^6(-1)^{\nu+1}a^{\nu}/\nu$ is a polynomial inverse to $\exp$, where $\exp(a)\coloneq\sum_{\nu=0}^6a^{\nu}/\nu!$ for $a$ with zero constant term.
For $\nu\in\{1,\ldots,6\}$, the degree-$\nu$ component of $\log S(y)$ lies in $\mathfrak L_\nu$ for every step control $y$, by the Baker--Campbell--Hausdorff formula.
The same is true for $y\in L^1$ by approximation.
In particular, if $S_1(y)=S_2(y)=0$, then $(S(y)-1)^2$ starts in degree six, so in this case $S_\nu(y)$ is the degree-$\nu$ component of $\log S(y)$ and lies in $\mathfrak L_\nu$ for $\nu\in\{1,\ldots,5\}$.
\item\label{it: dsw}
\emph{Bracketing.}
For $\nu\ge1$ and $w_1,\ldots,w_\nu\in\mathfrak L_1=\R^k$ put
\[
 \operatorname{br}(w_1\otimes\cdots\otimes w_\nu)\coloneq[w_1,[w_2,\ldots[w_{\nu-1},w_\nu]\ldots]],
\]
and extend $\operatorname{br}$ linearly to the full tensor algebra.
By the Dynkin--Specht--Wever theorem~\cite[Theorem~1.1]{LakosDSW}, $\operatorname{br}$ is $\nu$ times the identity on $\mathfrak L_\nu$.
\item\label{it: polynomial}
\emph{Variations.} For $w\in\mathfrak L_1=\R^k$ and $t\in\R$, we have
\[
 \exp(tw)=\sum_{\nu=0}^6\frac{t^\nu}{\nu!}\,w^{\otimes\nu}\in\mathfrak T_1 .
\]
Its image under $\ev_X$ is the Taylor expansion of order six of the operator $\varphi\mapsto\varphi\circ e^{tX_w}$.
The map $S$ is a polynomial on $L^1$, and it has bounded coefficients since $|S_\nu(y)|\le\|y\|_1^\nu/\nu!$.
Its differential at the constant control $w$ in a direction $\tilde w\in L^1([a_0,a_1];\R^k)$ is, by direct computation,
\begin{equation}\label{eq: free variation}
 \mathrm{d}S(w)[\tilde w]=\int_{a_0}^{a_1}\exp((t-a_0)w)\,\tilde w(t)\,\exp((a_1-t)w)\,\mathrm{d}t .
\end{equation}
This is the free form of the variations formula of chronological calculus~\cite[\S2.7]{AgrachevSachkov2004}.
\end{enumerate}

\emph{Truncation.}
We will estimate the displacement on one cell by the Volterra expansion.
Recall that for $y\in L^1([a_0,a_1];\R^k)$ and a smooth function $\varphi$ on the chart, the Volterra expansion through degree six with integral remainder~\cite[Ch.~2]{AgrachevSachkov2004} gives, for $\ell$ sufficiently small,
\begin{equation}\label{eq: ordered remainder}
 \varphi\circ P_{a_0}^{a_1}(\ell y)=\sum_{\nu=0}^6\ell^\nu\ev_X(S_\nu(y))\varphi+\ell^7\rho_7(y)\varphi,
\end{equation}
where the remainder is
\[
 \rho_7(y)\varphi\coloneq\int_{a_0<t_1<\cdots<t_7<a_1}
 \big((X_{y(t_1)}\circ\cdots\circ X_{y(t_7)})\varphi\big)\circ P_{a_0}^{t_1}(\ell y)\,\mathrm{d}t_1\cdots\mathrm{d}t_7 .
\]
Let $y_1,y_2$ be controls in a bounded set of $L^1$, and let $\ell$ be small.
Since $X_w$ is linear in $w$, the field $X_{y_1(t)}-X_{y_2(t)}=X_{y_1(t)-y_2(t)}$ has $C^{a}$ norm at most $C_{a}|y_1(t)-y_2(t)|$ on a fixed compact neighborhood in the chart, for each $a\in\N$.
So Gronwall's inequality gives $\|P_{a_0}^t(\ell y_1)-P_{a_0}^t(\ell y_2)\|_{C^1}\le C\ell\|y_1-y_2\|_1$.
With the evaluation point held fixed, the integrand of $\rho_7(y)\varphi$ is linear in each of $y(t_1),\ldots,y(t_7)$.
Replace $y_1$ by $y_2$ term by term, first in the seven slots, one at a time, and then in the evaluation point $P_{a_0}^{t_1}(\ell y)$.
Each step changes the integral by at most $C_\varphi\|y_1-y_2\|_1$, so
\begin{equation}\label{eq: ordered remainder derivatives}
 \|\rho_7(y_1)\varphi-\rho_7(y_2)\varphi\|_{C^1}\le C_\varphi\|y_1-y_2\|_1 ,
\end{equation}
where the constant $C_\varphi$ depends on $\varphi$.

\begin{lemma}[Displacement on a cell]\label{lm: comparison cell}
Let $\gamma:[0,1]\to M$ be a geodesic with degree of abnormality $D\in\{2,3,\ldots\}$.
Fix correction data with degrees $d_i$ and transported covectors $p^i$ as in Definition~\ref{def: graded needles}.
Using the same reference frame, choose cell replacement data with $n$ cells of length $\ell$ and deviations $\sigma_j$ as in Definition~\ref{def: cell replacement}.
Denote by $b_j$ the left endpoint of the $j$th cell.
Let $v$ be a cell replacement and $R_j$ the associated relative flows.
Then, for all sufficiently small $\ell>0$, every $j\in\{1,\ldots,n\}$ and every $i$ with $d_i\in\{3,\ldots,D+1\}$, we have
\begin{align}
 \|R_j-\mathrm{Id}\|_{C^1}
 &\le C(\ell^3\sigma_j^2+\ell^7\sigma_j),\label{eq: size of relative flow}\\
 |\langle p^i(b_j),R_j(\gamma(b_j))-\gamma(b_j)\rangle|
 &\le C\ell^{1+\min\{d_i,5\}}\sigma_j(\sigma_j+\ell).\label{eq: cell pairing}
\end{align}
\end{lemma}

\begin{proof}
Fix a cell, let $\bar u_j(t)\coloneq-u_j(1-t)$ for $t\in[0,1]$ be the reversed negative of $u_j$, and consider the controls $y\coloneq u_j*\bar u_j$ and $\widetilde y\coloneq\widetilde u_j*\bar u_j$ on $[0,2]$.
After rescaling time,~\eqref{eq: relative cell flow} and~\ref{it: chen} give
\[
 R_j=P_0^2(\ell\widetilde y),\qquad P_0^2(\ell y)=\mathrm{Id},\qquad S(y)=1,\qquad S(\widetilde y)=S(\widetilde u_j)S(u_j)^{-1}.
\]
As $\|\widetilde u_j-m_j\|_1$ and $\|u_j-m_j\|_1$ are at most $\sigma_j\le\|u_j\|_2=\|u\|_\infty$, the controls $\widetilde y$, $y$ and $m_j*(-m_j)$ lie within $2\sigma_j$ of each other in $L^1$.

\emph{The tensors $S_\nu(\widetilde y)$.}
By~\eqref{eq: matched moments} with $j=0$ and by~\eqref{eq: matched iterated integrals}, $S_1$ and $S_2$ take the same values at $\widetilde u_j$ and $u_j$.
By~\eqref{eq: free variation}, the component of degree $\nu\le6$ of $\mathrm{d}S(m_j)[w]$ integrates $w$ against polynomials of degree $\nu-1\le5$, so $\mathrm{d}S(m_j)[\widetilde u_j-u_j]=0$ by~\eqref{eq: matched moments}.
As $S$ is a polynomial with bounded coefficients by~\ref{it: polynomial}, Taylor expansion at $m_j$ gives $S(\widetilde u_j)-S(u_j)=O(\sigma_j^2)$.
Multiplying by the bounded factor $S(u_j)^{-1}=S(\bar u_j)$, we obtain
\begin{equation}\label{eq: vanished tensor terms}
 S_1(\widetilde y)=S_2(\widetilde y)=0,\qquad |S_\nu(\widetilde y)|\le C\sigma_j^2\quad(\nu\in\{3,\ldots,6\}).
\end{equation}
By~\ref{it: lie}, $S_\nu(\widetilde y)\in\mathfrak L_\nu$ for $\nu\in\{3,4,5\}$.

\emph{Expansion.}
By~\eqref{eq: ordered remainder} and~\eqref{eq: vanished tensor terms},
\begin{equation}\label{eq: r4 cell}
 \varphi\circ R_j-\varphi=\sum_{\nu=3}^6\ell^\nu\ev_X(S_\nu(\widetilde y))\varphi+\ell^7\rho_7(\widetilde y)\varphi .
\end{equation}
For $\nu\in\{3,4,5\}$ the term of order $\nu$ is a vector field with values in $\Delta^\nu$ applied to $\varphi$; the term of order six need not be one.
The same expansion for $y$ gives $\rho_7(y)\varphi=0$, so~\eqref{eq: ordered remainder derivatives} and $\|\widetilde y-y\|_1\le2\sigma_j$ give $\|\rho_7(\widetilde y)\varphi\|_{C^1}\le C_\varphi\sigma_j$.
Take for $\varphi$ the chart coordinates. By~\eqref{eq: vanished tensor terms}, each term of the sum in~\eqref{eq: r4 cell} has $C^1$ norm at most $C\ell^\nu\sigma_j^2\le C\ell^3\sigma_j^2$, and this gives~\eqref{eq: size of relative flow}.

\emph{Projection.}
Fix a correction of degree $d_i\in\{3,\ldots,D+1\}$.
Define linear forms on $\mathfrak L$ by $\lambda_t(L)\coloneq\langle p^i(t),\ev_X(L)(\gamma(t))\rangle$ for $t\in I$.
By~\eqref{eq: needle annihilation}, $\lambda_t$ vanishes on $\mathfrak L_\nu$ for $\nu\in\{1,\ldots,\min\{6,d_i-1\}\}$.
Apply~\eqref{eq: r4 cell} to the coordinate functions $\varphi=x^1,\ldots,x^{\dim M}$ of the chart and evaluate at $\gamma(b_j)$.
The left sides form the coordinate vector of $R_j(\gamma(b_j))-\gamma(b_j)$.
For $\nu\in\{3,4,5\}$, the operator $\ev_X(S_\nu(\widetilde y))$ is a vector field, so applied to the coordinate functions at $\gamma(b_j)$ it gives the coordinate vector of $\ev_X(S_\nu(\widetilde y))(\gamma(b_j))$.
Pairing with $p^i(b_j)$, the term of order $\nu\in\{3,4,5\}$ contributes $\ell^\nu\lambda_{b_j}(S_\nu(\widetilde y))$, which vanishes for $\nu<d_i$.
The terms with $\min\{d_i,5\}<\nu\le6$ are $O(\ell^{1+\min\{d_i,5\}}\sigma_j^2)$, and the remainder is $O(\ell^7\sigma_j)$.
This proves~\eqref{eq: cell pairing} for $d_i\ge6$.
For $d_i\in\{3,4,5\}$ it remains to show that
\begin{equation}\label{eq: degree d term}
 |\lambda_{b_j}(S_{d_i}(\widetilde y))|\le C\ell\sigma_j(\sigma_j+\ell).
\end{equation}

\emph{The outer bracket.}
Put $\Lambda_j w\coloneq\lambda_{b_j}([w,\cdot\,])\in\mathfrak L_{d_i-1}^*$ for $w\in\mathfrak L_1$.
To gain the factor $\ell$ in~\eqref{eq: degree d term}, we approximate $\Lambda_j u_j$ and $\Lambda_j\widetilde u_j$ by the same linear function of time.
By the adjoint equation~\eqref{eq:PMP abnormal} and the bracket identity for $\ev_X$,
\begin{equation}\label{eq: abnormality rows}
 \frac{\mathrm{d}}{\mathrm{d}s}\lambda_s(L)=\lambda_s([u(s),L])\quad\text{a.e.}
 \qquad\Bigl(L\in\textstyle\bigoplus_{\nu=1}^5\mathfrak L_\nu\Bigr).
\end{equation}
Since $\lambda_s$ vanishes on $\mathfrak L_{d_i-1}$, so does $\lambda_{b_j+\ell t}([u_j(t),\cdot\,])$ for a.e.\ $t$.
Holding $u_j(t)$ fixed and integrating~\eqref{eq: abnormality rows} on $[b_j,b_j+\ell t]$ gives
\[
 \Lambda_j u_j(t)=-\ell\int_0^t\lambda_{b_j+\ell s}\big([u_j(s),[u_j(t),\cdot\,]]\big)\,\mathrm{d}s.
\]
Replacing $\lambda_{b_j+\ell s}$ by $\lambda_{b_j}$ and $u_j(s),u_j(t)$ by $m_j$ gives $tA_j$, where
$A_j\coloneq-\ell\,\lambda_{b_j}([m_j,[m_j,\cdot\,]])$.
The error in $L^2(0,1)$ is $O(\ell^2+\ell\sigma_j)$ since $\lambda$ is Lipschitz, $|u_j|=\|u\|_\infty$ almost everywhere and $\|u_j-m_j\|_2=\sigma_j$.
Thus~\eqref{eq: affine replacement} with $Q(t)=tA_j-\Lambda_j m_j$ gives
\begin{equation}\label{eq: r4 frozen}
 \|\Lambda_j\widetilde u_j-tA_j\|_2
 \le 2\|\Lambda_j u_j-tA_j\|_2\le C\ell(\sigma_j+\ell).
\end{equation}

\emph{Moment cancellation.}
For $z\in\{y,\widetilde y\}$,~\ref{it: lie} and~\ref{it: dsw} give
\begin{equation}\label{eq: degree d splitting}
 d_i\,\lambda_{b_j}(S_{d_i}(z))
 =\int_{0<t_1<\cdots<t_{d_i}<2}
 (\Lambda_j z(t_1))\bigl[\operatorname{br}(z(t_2)\otimes\cdots\otimes z(t_{d_i}))\bigr]\,
 \mathrm{d}t_1\cdots\mathrm{d}t_{d_i}.
\end{equation}
Subtract~\eqref{eq: degree d splitting} for $y$ from that for $\widetilde y$.
Since $S(y)=1$ and the integrands agree for $t_1\ge1$, it suffices to estimate the difference over $t_1<1$.

In the last $d_i-1$ slots, write $z$ as $m_j*(-m_j)$ plus a deviation of $L^1$ norm at most $2\sigma_j$.
Since $[m_j,m_j]=0$, every nonzero term contains a deviation in one of the last two slots.
Thus by~\eqref{eq: r4 frozen} replacing $\Lambda_j z(t_1)$ by $t_1A_j$ costs at most $C\ell\sigma_j(\sigma_j+\ell)$.
Terms with at least two deviations are then $O(\ell\sigma_j^2)$ since $|A_j|\le C\ell$.

If the only deviation occurs at time $s$, subtraction leaves $(\widetilde u_j-u_j)(s)$ for $s<1$ and zero otherwise.
For a deviation in the last slot, rescaling the earlier times to $[0,1]$ gives a factor $s^{d_i}$, including one power from $t_1$.
For the penultimate slot this gives $s^{d_i-1}$, and the last factor integrates to $(1-s)m_j-m_j=-sm_j$.
Both terms vanish by~\eqref{eq: matched moments} since $d_i\le5$.
This proves~\eqref{eq: degree d term}.
\end{proof}

\subsection{Composition of the cell displacements}\label{sub: composition}

\begin{lemma}[Bounds for the correction parameters]\label{lm: comparison endpoint}
Let $\gamma:[0,1]\to M$ be a geodesic with degree of abnormality $D\in\{2,3,\ldots\}$.
Choose correction data with transported covectors $p^i$ as in Definition~\ref{def: graded needles}.
Let $I$ be a closed interval with no sampling time in its interior, as in Definition~\ref{def: perturbed endpoint}.
Using the same reference frame, choose cell replacement data on $I$ as in Definition~\ref{def: cell replacement}.
Denote by $n$ the number of cells, by $\ell$ the cell length and by $b_j$ the left endpoint of the $j$th cell.
Let $v$ be a cell replacement and $R_j$ the associated relative flows.
If $\ell$ is sufficiently small, every exact endpoint correction $s$ from Lemma~\ref{lm: end point map compensate} for $v$ satisfies
\begin{equation}\label{eq: r4 composed}
 |s|\le C\mathcal{R},\qquad
 |s_i|\le C\mathcal{R}^2+\sum_j|\langle p^i(b_j),R_j(\gamma(b_j))-\gamma(b_j)\rangle|,
\end{equation}
where $\mathcal{R}\coloneq\sum_j\|R_j-\mathrm{Id}\|_{C^1}$.
\end{lemma}

\begin{proof}
Write $I=[\alpha,\beta]$.
By Remark~\ref{rem: cell replacement size}, $\|v\|_{L^2(I)}$ tends to zero with $\ell$, uniformly in the cells and in $\tau$.
Fix a compact neighborhood $V$ of $\gamma(I)$ in the chart.
Applying Gronwall's inequality to the flows of $u+v$ and $u$ on $I_j$ and to their first variations, we obtain from~\eqref{eq: relative cell flow}
\[
 \|R_j-\mathrm{Id}\|_{C^1(V)}\le C\|v\|_{L^1(I_j)}
\]
uniformly in $j$ for $\|v\|_{L^2(I)}$ sufficiently small, since the fields $X_a$ are smooth and compactly supported.
As the cells have disjoint interiors and $|I|\le1$, we obtain $\mathcal R\le C\|v\|_{L^1(I)}\le C\|v\|_{L^2(I)}$.
Put $b_0\coloneq\alpha$ and $\Phi_0\coloneq\mathrm{Id}$, and define recursively
\[
 \Phi_j\coloneq R_j\circ P_{b_{j-1}}^{b_j}(u)\circ\Phi_{j-1}\quad(j\in\{1,\ldots,n\}),\qquad
 G_j\coloneq P_{b_j}^\beta(u)\circ\Phi_j\quad(j\in\{0,\ldots,n\}).
\]
Since $b_{j-1}+\ell\le b_j$ for $j\ge2$,~\eqref{eq: relative cell flow} shows that $P_{b_{j-1}}^{b_j}(u)\circ\Phi_{j-1}$ is the flow from $\alpha$ to $b_j$ of the control that equals $\widetilde u$ on the first $j-1$ cells and $u$ elsewhere, and that $G_j$ is the flow from $\alpha$ to $\beta$ of the control that equals $\widetilde u$ on the first $j$ cells and $u$ elsewhere on $I$.
Thus $G_0=P_\alpha^\beta(u)$, $G_n=P_\alpha^\beta(\widetilde u)$, and
\[
 G_{j-1}=P_{b_j}^\beta(u)\circ P_{b_{j-1}}^{b_j}(u)\circ\Phi_{j-1},\qquad
 G_j=P_{b_j}^\beta(u)\circ R_j\circ P_{b_{j-1}}^{b_j}(u)\circ\Phi_{j-1}.
\]
Fix a compact neighborhood $U$ of $\gamma(\alpha)$ in the chart.
The control defining $P_{b_{j-1}}^{b_j}(u)\circ\Phi_{j-1}$ differs from $u$ in $L^1$ by at most $\|v\|_{L^1(I)}\le\|v\|_{L^2(I)}$.
By Gronwall's inequality, as in the proof of~\eqref{eq: ordered remainder derivatives}, if $U$ and $\|v\|_{L^2(I)}$ are small, then $P_{b_{j-1}}^{b_j}(u)\circ\Phi_{j-1}$ maps $U$ into $V$ and has $C^1(U)$ norm at most $C$.
The flows $P_s^t(u)$ with $s,t\in I$ have $C^2$ norms bounded by $C$ on a fixed-radius neighborhood of $\gamma(s)$.
The bounds are uniform in $j$, $n$ and the cells.
The chain rule gives $\|G_j-G_{j-1}\|_{C^1(U)}\le C\|R_j-\mathrm{Id}\|_{C^1(V)}$, and summing over $j$ gives $\|G_j-G_0\|_{C^1(U)}\le C\mathcal{R}$ for every $j$.

No sampling time lies in the interior of $I$, so $\mathcal E(s,v)$ is obtained from $\mathcal E(s,0)$ by replacing $G_0$ with $G_n$.
Hence, for small $s$, $\mathcal E(s,v)$ and $\partial_1\mathcal E(s,v)$ differ from their values at $v=0$ by $O(\mathcal{R})$.
So $|\zeta|+\kappa\le C\mathcal{R}$ in~\eqref{eq: endpoint defect}--\eqref{eq: derivative defect}, and~\eqref{eq: inverse bounds} gives $|s|\le C\mathcal{R}$ and $|s_i+\zeta_i|\le C\mathcal{R}^2$ for every correction $s$ as in Lemma~\ref{lm: end point map compensate}.

It remains to compute $\zeta_i$ up to $O(\mathcal{R}^2)$.
Let $x_j\coloneq\big(P_{b_{j-1}}^{b_j}(u)\circ\Phi_{j-1}\big)(\gamma(\alpha))$ be the position at time $b_j$ of the curve driven by the control of $G_{j-1}$.
Since $\gamma(b_j)=\big(P_\beta^{b_j}(u)\circ G_0\big)(\gamma(\alpha))$, we have $|x_j-\gamma(b_j)|\le C\mathcal{R}$.
In the coordinates of Definition~\ref{def: perturbed endpoint}, the telescoping sum over $j$ gives
\[
 \zeta=\sum_j\Big(\big(P_{b_j}^1(u)\circ R_j\big)(x_j)-P_{b_j}^1(u)(x_j)\Big).
\]
Expand $P_{b_j}^1(u)$ to first order at $\gamma(b_j)$.
By Definition~\ref{def: graded needles}, the $i$th coordinate of its differential there is $p^i(b_j)$.
The error in the $j$th term is $O\big(\|R_j-\mathrm{Id}\|_{C^1}(|x_j-\gamma(b_j)|+\|R_j-\mathrm{Id}\|_{C^0})\big)=O(\mathcal{R}\|R_j-\mathrm{Id}\|_{C^1})$.
Summing over $j$ gives $\zeta_i=\sum_j\langle p^i(b_j),R_j(\gamma(b_j))-\gamma(b_j)\rangle+O(\mathcal{R}^2)$.
\end{proof}

\Needspace{22\baselineskip}
\subsection{The energy comparison}\label{sub: energy comparison}

\begin{lemma}[Energy and second differences]\label{lm: second difference comparison}
Let $M$ be a sub-Riemannian manifold, let $\gamma\colon[0,1]\to M$ be a geodesic with degree of abnormality $D\in\{2,3,\ldots\}$, and let $u$ be a reference control for $\gamma$ (see Definition~\ref{def: reference fields}).
Then there exists $\tau_0>0$ with the following property.
For each $t_0\in[0,1]$, there exist a closed interval $I\subseteq[0,1]$ with $t_0$ in its relative interior and constants $C>0$ and $\ell_0\in(0,|I|/4)$ such that, for every $\tau\in(0,\tau_0)$ and every $\ell\in(0,\ell_0]$, we have
\begin{equation}\label{eq: comparison local modulus}
 \modulus_2(u|_I,\ell\tau)\le
 \underbrace{C\ell^{\frac{\min\{D+1,5\}}{2(D+1)}}w^{\frac{1}{D+1}}}_{\text{cell displacements}}
 \quad+\quad\underbrace{C\ell^{\frac{2}{D+1}}w^{\frac{2}{D+1}}}_{\text{quadratic error}}
 \quad+\quad\underbrace{C\tau^{3/2}w}_{\mathclap{\substack{\text{replacement loss}\\\text{by Lemma~\ref{lm: r4 compression}}}}},
\end{equation}
where
\begin{equation}\label{eq: comparison w}
 w\coloneq\max\{\ell,\,\modulus_1(u|_I,\ell)\}.
\end{equation}
We can take $\tau_0\coloneq\tau_0(k,5)\in(0,1/4)$ as in Lemma~\ref{lm: r4 compression}, where $k$ is the rank of $\Delta$.
\end{lemma}

\begin{proof}
Fix $t_0\in[0,1]$ and a reference frame in which $u$ is the reference control of $\gamma$.
By Lemma~\ref{lm: graded needles}, choose graded correction data for the whole geodesic with no sampling time at $t_0$.
Take a closed neighborhood $I=[\alpha,\beta]$ of $t_0$ in $[0,1]$ avoiding all sampling times, with $\gamma(I)$ in one chart.
By Remark~\ref{rem: cell replacement size}, we may choose $\ell_0\in(0,|I|/4)$ so small that $w\le1$ and Lemmas~\ref{lm: comparison cell} and~\ref{lm: comparison endpoint} apply uniformly for $\ell\le\ell_0$.

Fix a step $0<\delta\le\ell\tau$ in the supremum defining $\modulus_2(u|_I,\ell\tau)$ in~\eqref{eq: moduli}.
Take any family of cells of length $\ell$ in $I$.
On the rescaled cells the corresponding step is $\tau'\coloneq\delta/\ell\le\tau$, since
\[
 \Delta_{\tau'}^2u_j(t)=\Delta_\delta^2u(b_j+\ell t)\qquad(0\le t\le1-2\tau').
\]
Choose a cell replacement $v$ as in Definition~\ref{def: cell replacement} with $\tau'$ in place of $\tau$ and an exact endpoint correction $s$ for $v$ as in Lemma~\ref{lm: end point map compensate}.
By Cauchy--Schwarz and~\eqref{eq: comparison variance},
\[
 \sum_j\ell\sigma_j(\sigma_j+\ell)\le\sigma^2+\ell\sigma\overset{\eqref{eq: comparison w}}{\le}2w^2.
\]
As $\ell\le 1$, summing the cell estimates~\eqref{eq: size of relative flow}--\eqref{eq: cell pairing} in~\eqref{eq: r4 composed} gives
\[
 \mathcal{R}\le C(\ell w)^2,\qquad
 |s_i|\le C\bigl(\ell^{\min\{d_i,5\}}w^2+(\ell w)^4\bigr),
\]
where for $d_i\le2$ we used $|s_i|\le C\mathcal{R}$.
Since $d_i\le D+1$ and $\min\{d,5\}/d$ is nonincreasing,
\begin{equation}\label{eq: r4 price}
 \sum_i |s_i|^{1/d_i}
 \le C\bigl(\ell^{\min\{D+1,5\}}w^2+(\ell w)^4\bigr)^{1/(D+1)}.
\end{equation}
Rescale~\eqref{eq: replacement saving} to each cell and sum. By~\eqref{eq: graded key estimate},
\begin{equation}\label{eq: r4 energy}
 c\sum_j\|\Delta_\delta^2u\|_{L^2(b_j,b_j+\ell-2\delta)}^2
 \le \|u\|_{L^2(I)}^2-\|\widetilde u\|_{L^2(I)}^2+(\tau')^3\sigma^2
 \le C\sum_i |s_i|^{1/d_i}+\tau^3w^2.
\end{equation}

Take the two grids of full cells in $I$ starting at $\alpha$ and $\alpha+\ell/2$, and the single cell $[\beta-\ell,\beta]$ as a third family.
Consecutive left endpoints are at most $\ell/2$ apart.
Since $2\delta\le\ell/2$, every $[t,t+2\delta]\subset I$ lies in one of these cells.
Adding~\eqref{eq: r4 energy} for the three families and using~\eqref{eq: r4 price} gives~\eqref{eq: comparison local modulus} after taking square roots and the supremum over $0<\delta\le\ell\tau$.
\end{proof}

\Needspace{19\baselineskip}
\subsection{The first-difference bound}\label{sub: first difference bound}

\begin{lemma}[First-difference bound]\label{lm: first difference bound}
Let $M$ be a sub-Riemannian manifold and let $\gamma\colon[0,1]\to M$ be a geodesic with degree of abnormality $D\in\{2,3,\ldots\}$.
Let $u$ be a reference control for $\gamma$.
Then, for every $t_0\in[0,1]$, there exist a closed interval $I\subseteq[0,1]$ with $t_0$ in its relative interior and a constant $C_I>0$ such that
\begin{equation}\label{eq: lemma 4.6}
  \modulus_1(u|_I,h)\le C_I h^\theta\qquad \forall h\in(0,|I|/4),
\end{equation}
where
\begin{equation}\label{eq: exponent restrictions}
  \theta\coloneq\min\left\{
  \underbrace{\frac{\min\{D+1,5\}}{2D}}_{\text{cell projection}},\quad
  \underbrace{\frac{2}{D-1}}_{\text{quadratic error}}\right\}.
\end{equation}
\end{lemma}

\begin{proof}
Fix $t_0\in[0,1]$ and let $I$ be the interval given by Lemma~\ref{lm: second difference comparison}.
For $0<r<|I|/4$, put
\[
 M_r\coloneq 1+\sup_{r\le h<|I|/4}\frac{\modulus_2(u|_I,h)}{h^\theta}<\infty.
\]
Marchaud's inequality~\cite[Theorem~2.61, (2.125), p.~57]{Schumaker2007}, applied componentwise with $p=2$, $j=1$ and $r=2$, gives
\[
 \modulus_1(u|_I,h)\le Ch\left(\int_h^{|I|/4}\frac{\modulus_2(u|_I,s)}{s^2}\,\mathrm{d}s+\|u\|_{L^2(I)}\right)
 .
\]
Since $\theta<1$ by~\eqref{eq: exponent restrictions}, for $h\in[r,|I|/4)$ we obtain
\begin{equation}\label{eq: marchaud}
 \modulus_1(u|_I,h)\le Ch\left(1+M_r\int_h^{|I|/4}s^{\theta-2}\,\mathrm{d}s\right)
 \le C M_r h^\theta.
\end{equation}
It therefore suffices to bound $M_r$ independently of $r$.

Let $\tau_0$ and $\ell_0$ be as in Lemma~\ref{lm: second difference comparison}.
Let $0<\tau<\tau_0$.
For $r\le h\le\ell_0\tau$, write $h=\ell\tau$.
Since $r\le h\le\ell\le\ell_0<|I|/4$, we obtain from~\eqref{eq: comparison w} and~\eqref{eq: marchaud} that $w\le C M_r\ell^\theta$.
By~\eqref{eq: exponent restrictions}, the first two terms in~\eqref{eq: comparison local modulus} are then each at most $C M_r^{2/(D+1)}\ell^\theta$.
Divide~\eqref{eq: comparison local modulus} by $h^\theta$ and take the supremum, using $\modulus_2(u|_I,h)\le4\|u\|_{L^2(I)}$ for $h>\ell_0\tau$.
This gives
\begin{equation}\label{eq: second difference bootstrap}
 M_r\le C_\tau M_r^{2/(D+1)}+C\tau^{3/2-\theta}M_r,
\end{equation}
where $C$ and $C_\tau$ are independent of $r$, and $C$ is also independent of $\tau$.
Choose $\tau$ so small that $C\tau^{3/2-\theta}\le1/2$.
Then $M_r^{(D-1)/(D+1)}\le2C_\tau$ for all $r$.
Taking $r=h$ in~\eqref{eq: marchaud} gives~\eqref{eq: lemma 4.6}.
\end{proof}


\subsection{Proof of Theorem~\ref{thm: main}: Besov regularity}\label{sub: main theorem proof}

\begin{proof}
Let $\gamma:I_0\to M$ be a geodesic in a sub-Riemannian manifold $(M,\,\Delta,\,g)$, and let $D\coloneq {\rm deg_{ab}}(\gamma)$ be its degree of abnormality.
For $D=0$ the maximum principle gives a normal lift.
For $D=1$ a strictly abnormal geodesic would have an abnormal lift annihilating $\Delta^2$ by the Goh condition~\cite[Ch.~12]{ABB2020}, which would give $D\ge2$.
In both cases normality implies smoothness.

Suppose that $D\in\{2,3,\ldots\}$.
By an affine change of parameter we may assume that $I_0=[0,1]$.
We prove a first-difference bound on an interval about each time and apply Lemma~\ref{lm: besov globalization}.
Let $u$ be a reference control of $\gamma$ as in Definition~\ref{def: reference fields}.

We check that the exponent $\theta$ in~\eqref{eq: exponent restrictions} equals $\theta_D$ in~\eqref{eq: exponents}.
For $D\in\{2,3,4\}$, the first bound is smaller and equals $(D+1)/(2D)$.
For $D\in\{5,6,\ldots\}$, the first bound is $5/(2D)$ and $5(D-1)\ge4D$, so the second bound is at most the first.
The bounds coincide for $D=5$.
The minimum in~\eqref{eq: exponent restrictions} equals $\theta_D$ in both cases.

By Lemma~\ref{lm: first difference bound}, for every $t_0\in[0,1]$ there is a closed interval $I\subseteq[0,1]$ with $t_0$ in its relative interior such that $\modulus_1(u|_I,h)\le C_Ih^{\theta_D}$ for $h\in(0,|I|/4)$.

The relative interiors of these intervals cover $[0,1]$.
Lemma~\ref{lm: besov globalization} gives the asserted Besov regularity of $\gamma$.
For $D\in\{2,3,4\}$, the embedding $B^{\theta_D}_{2,\infty}\hookrightarrow B^{\theta_D-1/2}_{\infty,\infty}=C^{0,\theta_D-1/2}$ on an interval gives the asserted H\"older regularity of the embedded derivative~\cite[\S4.6.1]{Triebel1978}, \cite[Theorems~3.3.1 and~2.5.7]{Triebel1983}.
The same regularity holds in local coordinates by smoothness of the embedding.
\end{proof}

\appendix

\section{Geometric consequences}\label{sec: consequences}

In this appendix we derive the geometric consequences of Theorem~\ref{thm: main} stated in the introduction.
We first bound the degree of abnormality in terms of the step, with a sharper bound for rank-two structures and for Carnot groups, and deduce Corollary~\ref{cor: step intro}.
We then bound the Hausdorff dimension of the non-differentiability set of geodesics in Carnot groups in terms of the step (Corollary~\ref{rem: carnot exceptional}).

\subsection{Bounds on the degree of abnormality}\label{sub: maximum rank in dimension two}
In a sub-Riemannian manifold of step at most $s$, the degree of abnormality of every geodesic is at most $s-1$.
When the horizontal bundle has rank two, geodesics attaining this bound are smooth.

\begin{lemma}\label{lm: dim two}
Let $\gamma$ be a geodesic in a sub-Riemannian manifold $(M,\Delta)$ of rank two.
Let $s\in\N$ and assume that $\Delta^s_{\gamma(t)}=T_{\gamma(t)}M$ for all $t$.
If $\gamma$ is not smooth, then the degree of abnormality of $\gamma$ is at most $s-2$.
\end{lemma}
\begin{proof}
It is easy to see that we may assume that $\gamma$ has unit speed.
We prove the contrapositive.
Suppose that the degree of abnormality $D$ of $\gamma$ is at least $s-1$.
By Definition~\ref{def: degree of abnormality} and the hypothesis on $\Delta^s$, we have $D=s-1$.
The case $D=0$ follows from normality.
For $D\in\N$, choose an abnormal lift $p$ annihilating $\Delta^D$ along the arc.
Fix a time $t_0$ and a local orthonormal frame $X_1, X_2$ for $\Delta$.
Write $\dot\gamma=u_1X_1+u_2X_2$, with $|u|=1$ almost everywhere.
For a bracket $Y$ of length $D$ and a point $(q,p)$ in the cotangent chart, define the vector $\lambda(q,p)\coloneq(\lambda_1(q,p),\,\lambda_2(q,p))$ by
\begin{equation}\label{eq: rank two bracket pairing}
 \lambda_i(q,p)\coloneq \langle p,[X_i,Y](q)\rangle,\qquad i\in\{1,2\}.
\end{equation}
Differentiating the vanishing pairing gives, almost everywhere,
\begin{equation}\label{eq: rank two annihilation}
 0=\frac{\mathrm{d}}{\mathrm{d}t}\langle p,Y(\gamma)\rangle
 \overset{\eqref{eq:PMP abnormal}}{=}
 \sum_{i=1}^2u_i\langle p,[X_i,Y](\gamma)\rangle
 \overset{\eqref{eq: rank two bracket pairing}}{=}u\cdot\lambda(\gamma,p).
\end{equation}
The brackets $[X_i,Y]$ span $\Delta^{D+1}$ modulo $\Delta^D$. Since $p(t_0)\ne0$, some choice of $Y$ gives
$\lambda(\gamma(t_0),p(t_0))\ne0$. On a neighborhood where $\lambda\ne0$ put
$v\coloneq (-\lambda_2,\lambda_1)/|\lambda|$. Thus $u=\varepsilon v(\gamma,p)$ with
$\varepsilon(t)\in\{-1,1\}$ almost everywhere.
In coordinates the pair $(\gamma,p)$ solves $\tfrac{\mathrm{d}}{\mathrm{d}t}(\gamma,p)=\varepsilon F(\gamma,p)$ for the smooth vector field
\[
 F(q,p)\coloneq \sum_{i=1}^2v_i(q,p)\big(X_i(q),-p\,\mathrm{d}_qX_i\big).
\]
Locally $(\gamma,p)$ follows the flow of $F$ for the signed time
$\tau(t)\coloneq \int_{t_0}^t\varepsilon(s)\,\mathrm{d}s$, by uniqueness for the controlled
equation. Equal clock values at distinct times would give equal endpoints
for a positive-length minimizing subarc. Thus $\tau$ is injective and
monotone. Its derivative has constant sign and magnitude one almost
everywhere. The projected flow is therefore smooth near $t_0$.
\end{proof}

In Carnot groups, we always have a stronger bound on the degree of abnormality:
\begin{remark}\label{rem: carnot}
Let $G$ be a Carnot group of step $s$.
Let $\gamma$ be a geodesic in $G$ that is not a line and is not contained in any left translate of a proper Carnot subgroup.
Then the degree of abnormality of $\gamma$ is at most $s-2$. Proofs of the latter claim are contained in~\cite{HakavuoriLeDonne2023} and~in \cite{LeDonneBook2025}.
\end{remark}

\subsection{Proof of Corollary~\ref{cor: step intro}: H\"older regularity in low step}\label{sub: consequences of step bounds}

\begin{proof}[Proof of Corollary~\ref{cor: step intro}]
By Theorem~\ref{thm: main}, it suffices to show that every geodesic $\gamma$ on a compact interval is smooth or has degree of abnormality $D\le4$.
\ref{it: step five} If $M$ has step at most five, then $D\le4$ by Definition~\ref{def: degree of abnormality}.
\ref{it: step six rank two} If $M$ has step at most six and $\Delta$ has rank two, then $\gamma$ is smooth or $D\le4$ by Lemma~\ref{lm: dim two} with $s=6$.
\ref{it: step six Carnot} Let $M=G$ be a Carnot group of step at most six, and let $a$ be the left endpoint of the parameter interval.
Translate the curve and the metric together so that $\gamma(a)=e$.
Let $V$ be the smallest subspace of the first layer containing $\mathrm{d}L_{\gamma(t)^{-1}}\dot\gamma(t)$ for almost every $t$.
The Lie algebra generated by $V$ is graded, and its connected subgroup $H$ is closed.
The left-invariant fields in $V$ are tangent to $H$, so uniqueness for the horizontal equation gives $\gamma(t)\in H$, and $\gamma$ minimizes length in the induced sub-Riemannian structure on $H$.
If $H$ is abelian, its stratifying distribution is its full tangent bundle and $\gamma$ is smooth.
Otherwise $H$ has step at most six, and Remark~\ref{rem: carnot} gives $D\le4$ for $\gamma$ in $H$.
Theorem~\ref{thm: main} in $H$ and the smoothness of the inclusion $H\hookrightarrow G$ give $\gamma\in C^{1,1/8}$.
\end{proof}

\subsection{Corollary~\ref{cor: exceptional} and the non-differentiability set in Carnot~groups}\label{sec: carnot tangents}

As noted in the introduction, Corollary~\ref{cor: exceptional} is an immediate consequence of classical Besov theory.
We draw one further consequence for geodesics in Carnot groups.

\begin{corollary}\label{rem: carnot exceptional}
Let $G$ be a Carnot group of step $s$.
Let $\gamma$ be a geodesic in $G$, and let $E_\gamma$ be as in Corollary~\ref{cor: exceptional}.
Then
\begin{itemize}[itemsep=1pt,topsep=3pt]
\item $E_\gamma=\varnothing$ if $s\le6$,
\item $\dim_{\mathrm H}E_\gamma\le1-4/(s-3)$ if $s\ge7$.
\end{itemize}
In particular, $\dim_{\mathrm H}E_\gamma=0$ in step seven.
\end{corollary}
\begin{proof}
Suppose that $E_\gamma\ne\varnothing$.
As in the proof of Corollary~\ref{cor: step intro}\ref{it: step six Carnot}, we translate $\gamma$ so that it starts at the identity and regard it as a geodesic in the smallest Carnot subgroup $H$ containing it.
This does not change $E_\gamma$, since left translation and the inclusion $H\hookrightarrow G$ are smooth embeddings.
Let $D$ be the degree of abnormality of $\gamma$ in $H$.
Since $\gamma$ is not a line and $H$ has step at most $s$, Remark~\ref{rem: carnot} gives $D\le s-2$.
By Corollary~\ref{cor: exceptional}, we have $D\ge5$, hence $s\ge7$, and
\[
 \dim_{\mathrm H}E_\gamma\le 1-\frac{4}{D-1}\le 1-\frac{4}{s-3}.\qedhere
\]
\end{proof}

\section*{Acknowledgments}
AI assistance was used to improve the regularity estimates and revise the exposition.

\begingroup
\small\raggedright
\address[Le Donne]{Department of Mathematics, University of Fribourg, Ch. du Musée 23, 1700 Fribourg}
\email{enrico.ledonne@unifr.ch}

\address[Lokutsievskiy]{Steklov Mathematical Institute of Russian Academy of Sciences, Moscow, Russia\\
HSE University}
\endgroup
\end{document}